\documentclass[11pt,a4paper]{article}
\usepackage[T1]{fontenc}
\usepackage[utf8]{inputenc}
\usepackage{amsmath,amsthm,mathtools}
\usepackage{newpxtext,newpxmath}
\usepackage[a4paper,hmargin=1.05in,top=1in,bottom=1in,headsep=16pt]{geometry}
\usepackage{tikz}
\usepackage{microtype,graphicx,booktabs,array,xcolor,enumitem,titlesec,fancyhdr,caption,needspace,float}
\definecolor{blueA}{HTML}{24506F}\definecolor{orangeA}{HTML}{B4482A}\definecolor{goldT}{HTML}{966800}\definecolor{greenA}{HTML}{2F6B3A}
\usepackage[colorlinks=true,linkcolor=blueA,citecolor=blueA,urlcolor=blueA]{hyperref}
\hypersetup{pdftitle={More than 3n+3 rich lines on n^2 points},pdfauthor={Nishant Bhargava}}
\titleformat{\section}{\centering\large\scshape}{\thesection.}{.5em}{}
\titleformat{\subsection}[runin]{\bfseries}{\thesubsection.}{.5em}{}[.]
\titlespacing*{\section}{0pt}{20pt plus 4pt}{9pt}\titlespacing*{\subsection}{0pt}{11pt plus 3pt}{.6em}
\fancypagestyle{plain}{\fancyhf{}\fancyfoot[C]{\small\thepage}}
\numberwithin{equation}{section}
\theoremstyle{plain}\newtheorem{theorem}{Theorem}[section]\newtheorem{lemma}[theorem]{Lemma}\newtheorem{proposition}[theorem]{Proposition}\newtheorem{corollary}[theorem]{Corollary}
\newtheorem*{question}{Question {\normalfont(Elkies \cite[Question 1a]{elkies})}}
\theoremstyle{definition}\newtheorem{definition}[theorem]{Definition}\newtheorem{example}[theorem]{Example}\newtheorem{problem}{Problem}
\theoremstyle{remark}\newtheorem{remark}[theorem]{Remark}
\newcommand{\Linf}{\ell_\infty}\newcommand{\ph}{\varphi}\newcommand{\R}{\mathbb R}

\newcommand{\abs}[1]{\lvert#1\rvert}
\newcommand{\Tn}{T_n(n^2)}\newcommand{\tn}{t_n(n^2)}\newcommand{\ts}{t_n^{(n+1)}(n^2)}
\begin{document}
\thispagestyle{plain}
\begin{center}
{\LARGE More than $3n+3$ rich lines on $n^2$ points\par}\vspace{12pt}
{\large\scshape Nishant Bhargava}\\[3pt]{\small Purdue University}\\[2pt]{\small\href{mailto:bharga57@purdue.edu}{\ttfamily bharga57@purdue.edu}}\\[4pt]{\small 27 December 2026}
\end{center}
\vspace{4pt}
\begin{center}\begin{minipage}{.86\textwidth}\small
{\scshape Abstract.} Let $\Tn$ be the largest number of lines that can each contain at least $n$ of $n^2$ points in the real plane. Elkies showed that $\Tn\ge3n+3$ for all even $n\ge4$ and asked whether equality holds. We show that it fails for infinitely many even $n$: if $n\equiv4\pmod6$ and $n\ge10$, there are $n^2$ points and $3n+6$ lines that contain exactly $n$ of them, while no line contains more. There are also $3n+4$ such lines if $n\equiv30\pmod{60}$ and $3n+5$ if $n\equiv26\pmod{60}$, and with sets found by computer equality fails for every even $n$ with $6\le n\le30$. It holds for $n=4$. For odd $n$ we obtain $3n+3$ lines if $n\ge7$, and between $3n+4$ and $3n+7$ lines in several residue classes. In the other direction we prove $\Tn<4.48\,n$ for all $n\ge4$, by an inequality for line arrangements. We also show that a constant larger than $3$ needs a different kind of construction: if all lines that contain at least $n$ of the points pass through one of $k$ given points, no four of them collinear, or are tangent to one of $k$ given algebraic curves of class at most $d$, then there are at most $3n+O_{k,d}(n^{5/6})$ such lines.


\end{minipage}\end{center}

\section{Introduction}
\subsection{The problem}
We study sets of $n^2$ points in the real plane for which many lines contain $n$ of the points. We use the notation of Elkies~\cite{elkies}.

\begin{definition}\label{def}
For a finite set $S\subset\R^2$ and an integer $k\ge2$, let $t_k(S)$ and $T_k(S)$ be the numbers of lines that contain exactly $k$ and at least $k$ points of $S$. Put
\[ \tn=\max_{\abs S=n^2}t_n(S),\qquad \Tn=\max_{\abs S=n^2}T_n(S),\qquad \ts=\max_{\substack{\abs S=n^2\\ T_{n+1}(S)=0}}t_n(S). \]
\end{definition}

In the last maximum no line may contain more than $n$ points. Clearly
\[ \ts\le\tn\le\Tn . \]
The square grid gives $\ts\ge2n+2$ for $n\ge3$: its rows, its columns and its two main diagonals. Sah~\cite{sah} improved the leading constant from $2$ to $3$; see also the review~\cite{szekely}. In the review~\cite{kelly} his result is stated in the form
\begin{equation}\label{eq:sah}
\Tn\ge\begin{cases}3n+3,& n\ge4\text{ even},\\ 3n,& n\ge3\text{ odd}.\end{cases}
\end{equation}
Elkies~\cite{elkies} obtained
\begin{equation}\label{eq:elkies0}
\tn\ge3n+3\qquad(n\ge4\text{ even})
\end{equation}
from two nested stars, and for odd $n$
\begin{equation}\label{eq:elkies}
\ts\ge3n+1\quad(n\ge7\text{ odd}),\qquad \Tn\ge3n+4\quad(n\equiv11\!\!\pmod{12}).
\end{equation}

\begin{question}
Is $\tn=\Tn=3n+3$ for $n=4,6,8,\dots$?
\end{question}

He remarks that this might be known for $n=4$ and is almost certainly open for every even $n\ge6$. The value $15$ is now listed as the maximum for $16$ points with exactly four on a line~\cite{oeis}.

\subsection{Results}
Our main result shows that the answer is negative for infinitely many $n$.

\begin{theorem}\label{main}
If $n\equiv4\pmod6$ and $n\ge10$, then $\ts\ge3n+6$. That is, there are $n^2$ points in $\R^2$ and $3n+6$ lines that each contain exactly $n$ of them, and no line contains more.
\end{theorem}

\begin{figure}[t]\centering
\includegraphics[width=.64\textwidth]{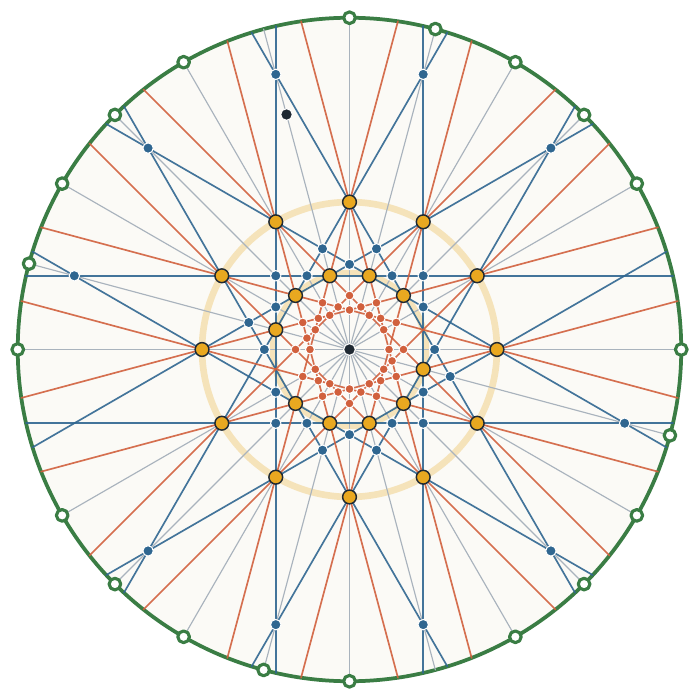}
\caption{Theorem~\ref{main} for $n=10$: $100$ points and $36$ lines of ten. The lines are the $12$ lines of the \textcolor{blueA}{outer star}, the $12$ lines of the \textcolor{orangeA}{inner star}, $11$ axes (grey), and the line at infinity. The disc shows a finite part of the plane. The \textcolor{greenA}{green circle} only stands for the line at infinity: a hollow mark on an axis is the common point at infinity of this axis and of all lines parallel to it, and opposite marks are the same point. The \textcolor{goldT}{gold} points are shared by the two stars. The black points are the centre $O$ and, near the top, the point $E$. The axis at $15^\circ$ is discarded, and the axis through $E$ has no mark because its point at infinity is not in the set.}\label{fig100}
\end{figure}

The first case, $100$ points with $36$ lines of ten, is shown in Figure~\ref{fig100}. For odd $n$ we improve~\eqref{eq:elkies} as follows.

\begin{theorem}\label{odd}
Let $n$ be odd.
\begin{enumerate}[label=(\alph*),leftmargin=2.4em,itemsep=1pt,topsep=3pt]
\item If $n\ge7$, then $\ts\ge3n+3$.
\item If $n\equiv5\pmod6$ and $n\ge11$, then $\ts\ge3n+5$.
\item If $n\equiv27\pmod{60}$, then $\ts\ge3n+7$.
\end{enumerate}
\end{theorem}

\begin{theorem}\label{mod3}
Let $n\ge15$ and suppose that $n\equiv3\pmod{12}$ or $n\equiv57\pmod{60}$. Then $\ts\ge3n+4$. That is, there are $n^2$ points in $\R^2$ and $3n+4$ lines that each contain exactly $n$ of them, and no line contains more.
\end{theorem}

For $n\equiv27\pmod{60}$ part (c) of Theorem~\ref{odd} gives more.

Two further classes of even $n$ are not covered by Theorem~\ref{main}.

\begin{theorem}\label{even2}
\begin{enumerate}[label=(\alph*),leftmargin=2.4em,itemsep=1pt,topsep=3pt]
\item If $n\equiv30\pmod{60}$, then $\ts\ge3n+4$.
\item If $n\equiv26\pmod{60}$, then $\ts\ge3n+5$.
\end{enumerate}
\end{theorem}

The sets of Theorem~\ref{mod3} and of part~(b) are of a different type: the two stars are not concentric. The case $n=6$ needs another construction.

\begin{theorem}\label{small}
$T_6(36)\ge22$.
\end{theorem}

For some other even $n$ we have sets that were found by computer, and a computer check also shows that no line contains seven of the $36$ points. This is described in Section~\ref{sec:small}.

\begin{proposition}[computer-assisted]\label{comp}
We have
\begin{gather*}
t_6^{(7)}(36)\ge22,\quad t_8^{(9)}(64)\ge28,\quad t_{12}^{(13)}(144)\ge42,\quad t_{14}^{(15)}(196)\ge49,\\
t_{18}^{(19)}(324)\ge60,\quad t_{20}^{(21)}(400)\ge65,\quad t_{24}^{(25)}(576)\ge76,\quad t_{26}^{(27)}(676)\ge85,\quad t_{30}^{(31)}(900)\ge96 .
\end{gather*}
\end{proposition}

We also prove two results in the opposite direction. The first holds for all sets of points.

\begin{theorem}\label{upper}
For all $n\ge4$,
\[ \Tn\le\frac{38n+3-\sqrt{124n^2+228n+609}}6<4.48\,n . \]
\end{theorem}

Together with~\eqref{eq:elkies0} these results answer the question of Elkies in the following cases.

\begin{corollary}\label{answer}
The answer to the question of Elkies is positive for $n=4$, that is, $t_4(16)=T_4(16)=15$. It is negative for every even $n$ with $6\le n\le30$, for all $n\equiv4\pmod6$ with $n\ge10$, and for all $n\equiv26$ and $n\equiv30\pmod{60}$.
\end{corollary}
\begin{proof}
For $n=4$ the bound of Theorem~\ref{upper} is smaller than $16$, and~\eqref{eq:elkies0} gives $t_4(16)\ge15$. The other cases follow from Theorems~\ref{main}, \ref{even2} and~\ref{small} and Proposition~\ref{comp}.
\end{proof}
The proof for $n=8$, $12$, $14$, $18$, $20$ and $24$ uses a computer, and the other cases do not. The smallest even $n$ that remains open is $n=32$.

The second result indicates why the constant $3$ appears in constructions with stars. We call a line \emph{rich} if it contains at least $n$ points of the given set of $n^2$ points. A \emph{pencil} is the set of all lines through a point of the projective plane, and the lines of the real plane are regarded as points of the dual plane.

\begin{theorem}\label{barrier}
For all $k,d\ge1$ there is a constant $A=A(k,d)$ with the following property. Let $C_1,\dots,C_k$ be different irreducible algebraic curves of degree at most $d$ in the complex dual plane, and suppose that no four of them are lines through a common point. Let $n\ge2$, let $P$ be a set of $n^2$ points in $\R^2$, and suppose that all but $e$ of the rich lines, regarded as points of the dual plane, lie on $C_1\cup\dots\cup C_k$. Then there are at most $3n+A\,n^{5/6}+e$ rich lines.
\end{theorem}

The tangents of a conic form a conic in the dual plane, and a pencil forms a line. The hypothesis therefore says that every rich line, with $e$ exceptions, is tangent to one of boundedly many curves of bounded class, or belongs to one of boundedly many pencils, and that no four of the centres of these pencils are collinear. For the sets of Theorems~\ref{main}, \ref{odd}, \ref{mod3} and~\ref{even2} it holds with $k=3$ and $e\le4$, except possibly for $n=11$: apart from at most four, the lines that we count are tangent to one of two conics or pass through one point, and the proofs show that there are no other rich lines.

The condition on the centres in Theorem~\ref{barrier} is needed for our proof. In a square grid, the lines of the four directions $(1,0)$, $(0,1)$, $(1,1)$ and $(1,-1)$ belong to four pencils with centres on the line at infinity, and every point of the grid lies on one line of each. We do not know whether such pencils can give more than $3n+o(n)$ rich lines. A construction with a constant larger than $3$ must therefore use four pencils with collinear centres, or a number of curves or degrees that grows with $n$.

\subsection{Related work}
The number of lines that contain at least $\sqrt N$ of $N$ points is $O(\sqrt N)$ by the theorem of Szemer\'edi and Trotter~\cite{st}, so $\Tn=O(n)$. Erd\H{o}s~\cite[p.~102]{erdos85} asked for the exact or asymptotic maximum, and in~\cite[p.~169]{erdos87} he suggested that the constant $3$ of Sah is perhaps best possible; see also~\cite[Problem 1069]{bloom}. Our constructions improve the additive term only. Explicit upper bounds follow from the crossing lemma: \cite[Theorem~7]{pw} with the constant of Ackerman~\cite{ackerman} gives about $14.5\,n$, and a recent preprint of Demin~\cite{demin} contains a bound of the same size. Inequalities for line arrangements give more. If the double count of Section~\ref{sec:upper} is used with Melchior's inequality, the result is a bound of about $6n$, and with the inequality of Shnurnikov~\cite{shn} it is about $5n$. Theorem~\ref{upper} uses another inequality of this type (Theorem~\ref{ineq}); the case in which all faces are triangles is due to Geis~\cite{geis}. Theorem~\ref{barrier} is a consequence of a theorem of Raz, Sharir and de Zeeuw~\cite{rsz} and, for the pencils, of a theorem of Roche-Newton and Warren~\cite{rnw}. When there are no pencils it is dual to their Corollary~6.3, combined with a double count.

The analogous problem with a fixed number $k$ of points on each line is the orchard problem. For $k=3$ see Burr, Gr\"unbaum and Sloane~\cite{bgs}, and Green and Tao~\cite{gt}, who determined the maximum for all large numbers of points. A survey of related questions is given by Brass, Moser and Pach~\cite{bmp}. Apart from the sets for $n=6$ and $n=8$ in~\cite{zenodo}, we found no earlier example with $\Tn>3n+3$ for an even $n$, and we found no earlier source for Theorems~\ref{odd} and~\ref{mod3} or for the general case of Theorem~\ref{ineq}.\footnote{In~\cite{kelly} the bound~\eqref{eq:sah} is stated for all $n\ge2$. The case $n=2$ must be excluded, since four points determine at most six lines.}

\begin{figure}[t]\centering
\includegraphics[width=\textwidth]{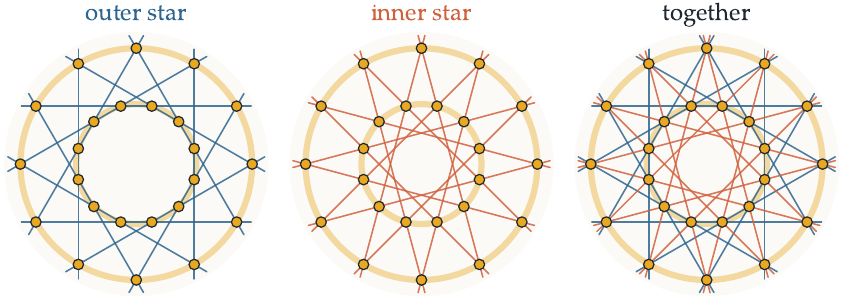}
\caption{The two stars for $N=12$ and the $24$ points of the two shared rings of Lemma~\ref{rings}.}\label{figrings}
\end{figure}

\subsection{Outline of the proof}
Let $S$ be a set of $n^2$ points with $L$ rich lines, each with exactly $n$ points, and let $r(p)$ be the number of rich lines through $p$. Counting incidences gives
\begin{equation}\label{eq:excess}
\sum_{p\in S}\bigl(r(p)-3\bigr)=n\,(L-3n) .
\end{equation}
So $L=3n$ if every point lies on three rich lines, and further lines need points on more than three. A star is a set of tangents of a circle in equally spaced directions. A usual crossing of a star lies on three lines, namely two lines of the star and an axis of symmetry.

Elkies uses two stars of $n+1$ lines each together with their $n+1$ axes of symmetry. We use stars of $N=n+2$ lines. The $2N$ star lines, the axes and the line at infinity then provide enough lines, but there are more than $n^2$ crossings. We save points in three ways.
\begin{enumerate}[label=(\roman*),leftmargin=2.4em,itemsep=2pt,topsep=4pt]
\item The ratio of the radii of the two stars is chosen so that two concentric rings of crossings of one star coincide with rings of the other (Lemma~\ref{rings}). This saves $2N$ points.
\item One axis is discarded, together with all points on it except the centre.
\item The point at infinity of the axis perpendicular to the discarded one is exchanged for a new point $E$ on that axis. Then every star line has lost exactly one point, and every remaining line contains exactly $n$ points.
\end{enumerate}
In~\eqref{eq:excess} the centre lies on $n+1$ lines and contributes $n-2$, the $2n+2$ remaining points of the shared rings lie on five lines and contribute $4n+4$, the points at infinity contribute $n$, and $E$ lies on one line and contributes $-2$. All other points contribute $0$. The sum is $6n$, which gives $L=3n+6$.

To show that no line contains more than $n$ points, we bound the number of crossings of a star on any other line (Lemma~\ref{poly}). The sets of Theorem~\ref{odd} and of Theorem~\ref{even2}(a) are variations of this construction. For Theorems~\ref{mod3} and~\ref{even2}(b) we work in the dual plane with two regular polygons, each of which is inscribed in a circle through the centre of the other.

The nested stars, and the identity behind (i), are due to Elkies~\cite{elkies}. When $12\mid N$, the two stars of Section~\ref{sec:stars} are the ones in his Figure~7. He uses them with $n=N-1$ and obtains $3n+4$ lines, some of which contain $n+1$ points. New in our construction are the choice $n=N-2$ with the steps (ii) and (iii), the case $N\equiv6\pmod{12}$, and the proof that no line contains more than $n$ points. Elkies asks, in connection with a problem on parallel lines, whether the identity can be exploited for $N=18,30,42,\dots$ as well. Theorem~\ref{main} does this for the present problem, but it does not answer his question on parallel lines.

\section{Two stars with two shared rings}\label{sec:stars}
\subsection{Notation}
We work in the real projective plane, with line at infinity $\Linf$. This is no restriction: a projective map that sends to infinity some line that misses all points of a finite set makes the set finite and preserves incidences. Fix
\[ N=6m\quad(m\ge2),\qquad u=\frac{\pi}{N}\le15^\circ,\qquad r=2\sin u<1 . \]
\emph{Direction} $k$ is the direction with angle $ku$, where $k$ is taken modulo $2N$. For $k$ modulo $N$, \emph{axis} $k$ is the line through the origin $O$ in direction $k$, and $I_k$ is its point at infinity. Since $N$ is even, the parity of $k$ is well defined in both cases.

\begin{definition}
The \emph{outer star} consists of the $N$ lines at distance $1$ from $O$ whose normals have even direction. The \emph{inner star} consists of the $N$ lines at distance $r$ from $O$ whose normals have direction $\equiv m+1\pmod2$.
\end{definition}

A line of the outer star with normal direction $g$ meets axis $g+j$, for $0<\abs j<N/2$, at the point in direction $g+j$ at distance $1/\cos(ju)$. There it crosses the line of the same star with normal direction $g+2j$. This leads to the following sets.

\begin{definition}
For $1\le j<N/2$, the \emph{outer ring} $j$ is the set of the $N$ points
\[ \text{at distance }\ \frac1{\cos(ju)}\ \text{ from $O$ in the directions}\ \equiv j\pmod2, \]
and the \emph{inner ring} $j$ is the set of the $N$ points
\[ \text{at distance }\ \frac r{\cos(ju)}\ \text{ from $O$ in the directions}\ \equiv m+1+j\pmod2 . \]
A \emph{ring point} is a point of any of these rings.
\end{definition}

Rings of the same star have different distances from $O$ and are therefore disjoint. Every line of a star contains exactly $N-2$ points of its own rings, one on each axis except the axis $g$ of its normal and the axis $g+N/2$ parallel to it.

\subsection{The shared rings}
\begin{lemma}\label{rings}
Exactly two inner rings coincide with outer rings, and all other rings are disjoint. One of the two shared rings lies on the even axes and the other on the odd axes. Every axis contains exactly $N-4$ ring points.
\end{lemma}
\begin{proof}
Inner ring $i$ and outer ring $j$ have the same distance exactly when $\cos(iu)=2\sin u\cos(ju)$. With $x=N/2-i$ and $y=N/2-j$, both between $1$ and $N/2-1$, this reads
\begin{equation}\label{eq:sin} \sin(xu)=2\sin u\,\sin(yu). \end{equation}
The right side is less than $2\sin u$, while $\sin 3u=\sin u\,(3-4\sin^2u)>2\sin u$ because $u<30^\circ$. Hence $x\in\{1,2\}$. For $x=1$ we get $\sin(yu)=\frac12$, so $y=m$, that is $(i,j)=(3m-1,2m)$. For $x=2$ we get $\sin(yu)=\cos u$, so $y=N/2-1$, that is $(i,j)=(3m-2,1)$. In the first case the inner ring has directions $\equiv m+1+3m-1\equiv 0$ and the outer ring $\equiv 2m\equiv0$; in the second case the directions are $\equiv m+1+3m-2\equiv 1$ and $\equiv 1$. So in both cases the rings coincide, and no other two rings have the same distance.

A ring has two opposite points on each axis of one parity and none on the other axes. If $m$ is odd, both stars have $(3m-1)/2$ rings on the even axes and as many on the odd axes. If $m$ is even, the outer star has $3m/2-1$ rings on the even axes and $3m/2$ on the odd axes, and the inner star has $3m/2$ and $3m/2-1$. In both cases there are $3m-1$ rings of each parity, or $3m-2$ after counting the shared ring once. That gives $2(3m-2)=N-4$ ring points on every axis.
\end{proof}

\begin{remark}[Why two rings coincide]
Both solutions come from the single identity
\[ \sin\theta\,\sin(90^\circ-\theta)=\tfrac12\sin2\theta=\sin30^\circ\,\sin2\theta \]
with $\theta=u$. Divided by $\sin30^\circ\sin(90^\circ-u)$, it reads $\sin u/\sin30^\circ=\sin2u/\sin(90^\circ-u)=2\sin u$, and the two quotients give the cases $x=1$ and $x=2$ of~\eqref{eq:sin}. The angle $30^\circ$ must be a multiple of $u=180^\circ/N$, and this is why $6$ has to divide $N$. Such coincidences among the diagonals of a regular polygon were classified by Bol~\cite{bol} and by Poonen and Rubinstein~\cite{pr}.
\end{remark}

\begin{example}[The case $N=12$]\label{ex1}
Here $m=2$, $u=15^\circ$ and $r=2\sin15^\circ=(\sqrt6-\sqrt2)/2\approx0.5176$. The five rings of each star are as follows.
\begin{center}\small\renewcommand{\arraystretch}{1.15}
\begin{tabular}{@{}l@{\quad}ccccc@{}}
\toprule
$j$ & 1 & 2 & 3 & 4 & 5\\\midrule
outer ring: distance & \textbf{1.0353} & 1.1547 & 1.4142 & \textbf{2} & 3.8637\\
\phantom{outer ring:} axes & \textbf{odd} & even & odd & \textbf{even} & odd\\\midrule
inner ring: distance & 0.5359 & 0.5977 & 0.7321 & \textbf{1.0353} & \textbf{2}\\
\phantom{inner ring:} axes & even & odd & even & \textbf{odd} & \textbf{even}\\
\bottomrule
\end{tabular}
\end{center}
Inner ring $4$ is outer ring $1$, and inner ring $5$ is outer ring $4$, as the proof predicts: $(i,j)=(3m-2,1)$ and $(3m-1,2m)$. This leaves $8$ different rings with $96$ points. Four rings lie on the even axes and four on the odd axes, so each axis contains $2\cdot4=8=N-4$ ring points.
\end{example}

\begin{lemma}\label{feet}
No line of either star passes through a ring point on the axis of its own normal.
\end{lemma}
\begin{proof}
The line meets that axis at distance $1$ (outer) or $r$ (inner) from $O$. Rings of the same star are farther out. An inner ring at distance $1$ would need $\sin(xu)=2\sin u$ with $x$ an integer; this fails for $x\le 2$ since $\sin 2u<2\sin u$, and for $3\le x\le N/2-1$ since $\sin(xu)\ge\sin3u>2\sin u$. An outer ring has distance greater than $1>r$.
\end{proof}

\section{Proof of Theorem \ref{main}}\label{sec:proof}
\subsection{The point set}
Let $n=N-2=6m-2$, so that $n=10,16,22,\dots$ for $m=2,3,4,\dots$. Put $a=1$ and $b=a+N/2$. Thus axis $a$ is an odd axis and axis $b$ is perpendicular to it. Let $S$ be the union of the following sets:
\begin{enumerate}[label=(S\arabic*),leftmargin=3.2em,itemsep=1pt,topsep=4pt]
\item the centre $O$;
\item the $(N-1)(N-4)$ ring points that do not lie on axis $a$;
\item the $N-2$ points at infinity $I_k$ with $k\ne a,b$;
\item one finite point $E\ne O$ on axis $b$ that lies on no other line through two of the points above.
\end{enumerate}
Such a point $E$ exists, since only finitely many points of axis $b$ are excluded. Hence
\begin{equation}\label{eq:size}
\abs S=1+(N-1)(N-4)+(N-2)+1=(N-2)^2=n^2 .
\end{equation}

\subsection{The lines}
\begin{proposition}\label{lines}
Each of the following $3N=3n+6$ lines contains exactly $n$ points of $S$: the line $\Linf$, the $N-1$ axes other than axis $a$, and the $2N$ lines of the two stars.
\end{proposition}
\begin{proof}
The line $\Linf$ contains the $N-2$ points (S3) and no others.

Axis $k$ with $k\ne a,b$ contains $O$, $N-4$ ring points by Lemma~\ref{rings}, and $I_k$. Axis $b$ contains $O$, $N-4$ ring points, and $E$. In both cases the number is $N-2$.

Let $\ell$ be a star line with normal direction $g$. It meets axis $g+j$ in a ring point for $0<\abs j<N/2$, it meets axis $g+N/2$ in $I_{g+N/2}$, and by Lemma~\ref{feet} its intersection with axis $g$ is not a ring point. It contains neither $O$ nor $E$. So there are $N-1$ candidates, and exactly one of them is missing from $S$:
\begin{itemize}[leftmargin=1.6em,itemsep=1pt,topsep=3pt]
\item if $a\not\equiv g,\,g+N/2\pmod N$, the ring point on axis $a$ is missing, while $I_{g+N/2}$ belongs to $S$ because $g+N/2\equiv b$ would imply $g\equiv a$;
\item if $a\equiv g+N/2$, the point $I_a$ is missing;
\item if $a\equiv g$, the point $I_{g+N/2}=I_b$ is missing.
\end{itemize}
Hence $\abs{\ell\cap S}=N-2=n$. The number of lines is $1+(N-1)+2N=3N=3n+6$.
\end{proof}

\begin{example}[The case $n=10$]
We continue Example~\ref{ex1}. The set $S$ has $1+88+10+1=100$ points, and the lines number $1+11+24=36$. Take the line of the outer star with normal direction $g=0$, the vertical line $x=1$. It meets the axes $\pm1,\dots,\pm5$ in ten ring points, at the distances $1.0353$, $1.1547$, $1.4142$, $2$ and $3.8637$ from $O$, one above and one below the horizontal axis, and it passes through $I_6$. The ring point on axis $a=1$ is not in $S$. This leaves $9+1=10$ points.
\end{example}

\subsection{All other lines}
It remains to prove that no line contains more than $n$ points of $S$.

The next lemma concerns a single star, and we state it for any number of lines.

\begin{lemma}\label{poly}
Let $N\ge3$, and consider $N$ lines at the same positive distance from $O$ whose normals point to the vertices of a regular $N$-gon. Let $\ell\ne\Linf$ be another line that does not pass through $O$. Then at most $(N+1)/3$ points of $\ell$, finite or at infinity, lie on two of the $N$ lines.
\end{lemma}
\begin{proof}
Polarity in the unit circle turns the $N$ lines into the vertices $v_0,\dots,v_{N-1}$, in counterclockwise order, of a regular $N$-gon on a circle $Q$ with centre $O$, and $\ell$ into a finite point $P\ne O$ that is not a vertex. We read the indices modulo $N$. The points of $\ell$ that lie on two of the lines become the lines through $P$ that contain two vertices; we call them \emph{chords}. (Parallel lines of the star correspond to opposite vertices, so points at infinity are included.) Let $x\ge1$ be the number of chords. Then $P\notin Q$, since a line meets $Q$ in at most two points and $P$ is not a vertex, and no vertex lies on two chords.

\emph{Let $P$ be outside $Q$.} The two tangents from $P$ divide $Q$ into a near and a far arc, and every chord has one vertex on each. Let the chords be $v_{a_i}v_{b_i}$, $1\le i\le x$, in the order in which a line turning about $P$ meets them, with $v_{a_i}$ on the near arc. The $2x$ vertices then have the cyclic order $v_{a_1},\dots,v_{a_x},v_{b_x},\dots,v_{b_1}$ on $Q$, read in one of its two orientations. For $i<x$ let there be $g_i$ steps of the $N$-gon from $v_{a_i}$ to $v_{a_{i+1}}$ and $h_i$ steps from $v_{b_{i+1}}$ to $v_{b_i}$ in this order. If $g_i=h_i$, then $a_i+b_i\equiv a_{i+1}+b_{i+1}\pmod N$ and the two chords are parallel, which is impossible for two different lines through $P$. So $g_i+h_i\ge3$. The two remaining steps of the cyclic order have length at least $1$, and therefore $3(x-1)+2\le N$.

\emph{Let $P$ be inside $Q$.} Turn a directed line about $P$ counterclockwise through a full turn. Its initial and its final point on $Q$ both move strictly counterclockwise, once around $Q$. The line passes through the $x$ chords in both directions, that is, through $2x$ directed chords. Let the $i$th one lead from $v_{a_i}$ to $v_{b_i}$, let $0<d_i<N$ with $d_i\equiv b_i-a_i\pmod N$, and read $i$ modulo $2x$. From the $i$th to the next directed chord the initial point advances by some number $g_i\ge1$ of steps of the $N$-gon and the final point by $h_i\ge1$ steps. Then $\sum(g_i+h_i)=2N$, where the sum extends over the full turn. The final point never meets the initial point, so $d_{i+1}-d_i=h_i-g_i$, and hence $\abs{d_{i+1}-d_i}\le g_i+h_i-2$. Summation gives
\[ \sum_{i=1}^{2x}\abs{d_{i+1}-d_i}\le 2N-4x . \]
The signed distance of $O$ from the $i$th directed chord is $R\cos(\pi d_i/N)$, where $R$ is the radius of $Q$. So it determines $d_i$. Since $P\ne O$, at most two directed lines through $P$ have a given signed distance from $O$. Hence every value occurs at most twice among the $2x$ integers $d_i$. There are at least $x$ different values, and the largest and the smallest differ by at least $x-1$. A closed cycle of integers with this property satisfies $\sum\abs{d_{i+1}-d_i}\ge2(x-1)$. So $2(x-1)\le2N-4x$, that is, $3x\le N+1$.
\end{proof}

\begin{proof}[Proof of Theorem \ref{main}]
By~\eqref{eq:size} and Proposition~\ref{lines} it suffices to consider a line $\ell$ that is not one of the $3N$ lines of the proposition.

If $O\in\ell$, then $\ell$ contains no other point of $S$, since all points of $S$ lie on $\Linf$ or on the axes other than $a$, and each $I_k$ in $S$ lies on axis $k$. If $E\in\ell$, then $\ell$ contains at most one other point of $S$ by the choice of $E$. In all other cases $\ell$ contains at most one point at infinity and, by Lemma~\ref{poly} applied to both stars, at most $2(N+1)/3$ ring points. Therefore
\[ \abs{\ell\cap S}\le\frac{2(N+1)}3+1\le N-2=n . \]
The last inequality holds for $N\ge11$. A projective map makes all points of $S$ finite.
\end{proof}

\section{Proof of Theorem \ref{odd}}\label{sec:odd}
All sets in this section have the same form. There are $n+1$ axes that each contain exactly $n$ points of the set, one of them $O$, and all points of the set lie on these axes. Hence the set has $1+(n+1)(n-1)=n^2$ points. To reach the number $n$ on every axis we add \emph{generic points}: finite points that are chosen one after another on a given axis, outside all star lines and all other lines through two points already chosen. A line that is not an axis and contains a generic point contains at most two points of the set. A line through $O$ that is not an axis contains no point except $O$.

As before, $N$ is even, $u=\pi/N$, and a star line with normal direction $g$ meets axis $g$ in the \emph{foot} of the perpendicular from $O$, axis $g+N/2$ at infinity, and every other axis in a ring point. We call $I_{g+N/2}$ a ring point as well in this section, since it lies on two parallel lines of the star. By Lemma~\ref{poly} a line that does not pass through $O$ and is neither $\Linf$ nor a star line contains at most $2\lfloor(N+1)/3\rfloor$ ring points of two stars.

\subsection{Part (a)}
Let $N=n+1\ge8$. We take two stars whose normals have the even directions, at the distances $\cos u$ and $\cos3u$ from $O$. The finite ring points on axis $j$ have the distances
\[ \frac{\cos u}{\cos(wu)}\quad\text{and}\quad\frac{\cos3u}{\cos(wu)},\qquad 1\le w\le N/2-1,\quad w\equiv j\pmod2 . \]
On an odd axis, $w=1$ in the first star and $w=3$ in the second give the same distance $1$. Counting the values of $w$, we find at most $N-4$ finite ring points on an axis $j\equiv N/2\pmod2$ and at most $N-2$ on every other axis. All star lines are parallel to axes of the first kind.

Let the set consist of $O$, all finite ring points, the points $I_j$ with $j\equiv N/2\pmod2$, and generic points that complete each axis to $n=N-1$ points. This is possible, since the axes contain at most $(N-4)+2$ and $(N-2)+1$ points before the completion.

No foot is a ring point. The rings of a star are farther from $O$ than its feet, and the rings of the first star are farther than the feet of the second. A foot of the first star on a ring of the second would give $\cos u\cos(wu)=\cos3u$ with $w\ge2$ even, that is,
\[ \cos((w+1)u)+\cos((w-1)u)=2\cos3u . \]
This is false, because the left side is larger than the right side for $w=2$ and smaller for $w\ge4$. So every star line contains exactly $N-1=n$ points of the set, one on each axis except the axis of its normal. Together with the $N$ axes these are $3N=3n+3$ lines. The line $\Linf$ contains $N/2$ points, and all other lines contain at most $2\lfloor(N+1)/3\rfloor\le N-1$ points. \qed

\subsection{Part (b)}
Let $n=N-1$ with $N=6m$, and take the two stars of Section~\ref{sec:stars}. Every axis contains $O$ and exactly $N-4$ finite ring points. By the proof of Lemma~\ref{feet}, no foot lies on another star line.

\emph{Let $m$ be odd.} Then $N/2$ is odd, all normals are even, and all star lines are parallel to odd axes. Let $h$ be a line that does not pass through $O$, is not parallel to an axis, and contains no ring point and no foot. Let $e_k$ be its intersection with axis $k$. The set consists of $O$, the finite ring points, the points $I_k$ and $e_k$ for $k\ne0$, and two generic points on axis $0$. Every axis then contains $1+(N-4)+2=N-1$ points. Every star line contains $N-2$ finite ring points and one point $I_k$ with $k$ odd, and it contains no $e_k$, since $e_k$ is neither a ring point nor a foot. The lines $\Linf$ and $h$ contain $N-1$ points each. Any other line contains at most $2\lfloor(N+1)/3\rfloor$ ring points, one point $e_k$, and one point $I_k$ with $k$ even. This is at most $N-1$, since $N\ge18$.

\emph{Let $m$ be even.} Now every $I_k$ is a ring point: for even $k$ it lies on two lines of the outer star, for odd $k$ on two lines of the inner star. Let $q$ be the point of outer ring $2$ in direction $0$; it lies on the outer lines with normal directions $\pm2$. We omit $I_{N/2}$ and $q$. The point $I_{N/2}$ lies on the outer lines with normal directions $0$ and $N$. To these four outer lines we return their feet, which lie on the axes $0$ (two feet), $2$ and $-2$. The points $I_{N/2}$ and $q$ lie on no inner line, because outer ring $2$ is not a shared ring and the inner feet have distance $r<1$. So every star line contains exactly $N-1$ points of the set
\[ \{O\}\cup\{\text{ring points}\}\cup\{\text{four feet}\}\setminus\{I_{N/2},q\}. \]
The axes $0$ and $\pm2$ contain $N-1$ points of this set, axis $N/2$ contains $N-3$, and all others contain $N-2$.

Let $h$ be the line through the two points of outer ring $N/2-2$ in the directions $0$ and $2$. (This ring lies on the even axes and is not ring $2$.) Its distance from $O$ is
\[ \frac{\cos u}{\cos((N/2-2)u)}=\frac{\cos u}{\sin2u}=\frac1{2\sin u}>1 , \]
so $h$ is not a star line and contains no foot. It is parallel to axis $1+N/2$ and contains the point $I_{1+N/2}$ of the set. We add the intersections of $h$ with all axes except $0$ and $\pm2$, as far as they are not yet in the set. Then $h$ contains at least $2+(N-3)=N-1$ points. If its intersection with axis $-2$ belongs to the set as well, we leave out one of the added points; there is one, since $h$ contains at most $2\lfloor(N+1)/3\rfloor<N-1$ ring points. The added points lie on no star line: they are not feet, and they differ from $I_{N/2}$ and $q$. Finally we complete all axes with generic points. The line $\Linf$ contains the $N-1$ points $I_k$ with $k\ne N/2$. Any other line contains at most $2\lfloor(N+1)/3\rfloor$ ring points, two feet and one added point of $h$, and
\[ 2\Bigl\lfloor\frac{N+1}3\Bigr\rfloor+3\le N-1 , \]
with equality for $N=12$.

In both cases the $N$ axes, the $2N$ star lines, $\Linf$ and $h$ contain exactly $n$ points each. These are $3N+2=3n+5$ lines. \qed

\begin{remark}
For $12\mid N$ Elkies~\cite{elkies} uses the same two stars. He completes each axis by the foot of a star line and obtains $3n+4$ lines, some of which contain $n+1$ points.
\end{remark}

\subsection{Part (c)}
Let $N=30s$ with $s$ odd, and $n=N-3$. Let $\ph=(1+\sqrt5)/2$. We take an outer star at distance $\ph$ and an inner star at distance $1$ from $O$, both with even normals. Outer ring $j$ has distance $\ph/\cos(ju)$ and inner ring $i$ has distance $1/\cos(iu)$; both lie on the axes of the parity of $j$ and $i$. Since $su=6^\circ$, the identities
\[ \frac{\cos18^\circ}{\cos54^\circ}=\frac{\cos36^\circ}{\cos60^\circ}=\frac{\cos60^\circ}{\cos72^\circ}=\ph \]
show that the outer rings $3s$, $6s$, $10s$ are the inner rings $9s$, $10s$, $12s$. One of these shared rings lies on the odd axes and two lie on the even axes. As $N/2=15s$ is odd, an even axis contains at most $(N-2)-4=N-6$ ring points, none at infinity, and an odd axis at most $(N-2)-2+1=N-3$, with the point at infinity included.

Let $c=5s$, so that $cu=30^\circ$. For $g\equiv0\pmod4$ let $q_g$ be the crossing of the outer lines with normal directions $g$ and $g+2c$. It is the point of outer ring $c$ in direction $g+c$. Since $2c\equiv2\pmod4$ and $4\mid 2N$, each outer line contains exactly one of the points $q_g$. Since $N\equiv2\pmod4$, each odd axis contains exactly one of them.

We need two facts. \emph{No $q_g$ lies on an inner line.} Otherwise $\ph/\cos30^\circ$ is the distance of an inner ring, since it is larger than $1$. So $2\cos30^\circ\cos72^\circ=\cos30^\circ/\ph=\cos(iu)$ for some $i$. A field automorphism that fixes $\sqrt3$ and maps $\sqrt5$ to $-\sqrt5$ sends the left side to $2\cos30^\circ\cos144^\circ<-1$, but it sends $\cos(iu)$ to the cosine of another angle, a contradiction. \emph{No foot of an outer line lies on another star line.} Otherwise $1/\ph=\cos(iu)$, and the same automorphism gives the value $-\ph<-1$, again a contradiction. The inner feet are nearer to $O$ than all ring points.

We discard the axes $1$ and $3$ and keep the other $N-2=n+1$ axes. The set consists of
\begin{itemize}[leftmargin=1.6em,itemsep=1pt,topsep=3pt]
\item $O$ and all ring points on the kept axes, except the points $q_g$;
\item the feet of all outer lines except the four lines through the points $q_g$ on the axes $1$ and $3$;
\item generic points that complete each kept axis to $n$ points.
\end{itemize}
Before the completion, a kept odd axis contains at most $1+(N-3)-1=N-3$ points, and an even axis at most $1+(N-6)+2=N-3$. A star line has its foot on an even axis, which is kept. So it has $N-3$ ring points on the kept axes. An inner line contains no other point of the set and loses none. An outer line whose point $q_g$ lies on a kept axis loses this point and gains its foot. For the four remaining outer lines $q_g$ was already discarded, and they gain nothing. So every star line contains exactly $N-3=n$ points.

The line $\Linf$ contains at most $N/2$ points, and the axes $1$ and $3$ contain only $O$. Any other line contains at most $2\lfloor(N+1)/3\rfloor$ ring points and two feet, and $2(N+1)/3+2\le N-3$ for $N\ge17$. The number of lines with exactly $n$ points is $(N-2)+2N=3n+7$. \qed

\section{Proof of Theorem \ref{even2}(a)}\label{sec:fam30}

Let $n\equiv30\pmod{60}$. The stars have the radii of Theorem~\ref{odd}(c), but now each of them has exactly $n$ lines. All axes, all star lines and $\Linf$ are used, and there are three further lines.

\subsection{The two stars}
Let $n=N=30s$ with $s$ odd, $u=\pi/N$, and $\ph=(1+\sqrt5)/2=2\cos36^\circ$. As before, directions are taken modulo $2N$ and axes modulo $N$, and $I_k$ is the point at infinity of axis $k$. For even $g$ modulo $2N$ let $a_g$ and $b_g$ be the lines with normal direction $g$ at distance $\ph$ and $1$ from $O$. The $N$ lines $a_g$ form the outer star and the $N$ lines $b_g$ the inner star. The \emph{foot} of a star line is its point nearest to $O$; it lies on axis $g$, which is an even axis. A \emph{ring point} is a point, finite or at infinity, that lies on two lines of the same star.

Let $\ell$ be a line of one of the stars, with normal direction $g$. For $0<\abs j<N/2$ it meets axis $g+j$ in the point in direction $g+j$ at distance $\ph/\cos(ju)$ or $1/\cos(ju)$ from $O$, where it crosses the line of its star with normal direction $g+2j$. It meets axis $g+N/2$ at infinity, together with the parallel line of its star. The lines of one star are tangents of a circle, so no three of them have a common point. Hence:
\begin{enumerate}[label=(\alph*),leftmargin=2.4em,itemsep=1pt,topsep=3pt]
\item Two lines of the same star meet on an axis. A star line contains exactly $N-1$ ring points of its own star, one on every axis except the axis of its foot.
\end{enumerate}
Since $N/2=15s$ is odd, the ring points at infinity are the points $I_k$ with $k$ odd, for both stars.

\begin{lemma}\label{fam30rings}
\begin{enumerate}[label=(\roman*),leftmargin=2.4em,itemsep=1pt,topsep=3pt]
\item An odd axis contains at most $N-3$ ring points, one of them at infinity. An even axis contains at most $N-6$ ring points, all of them finite.
\item A foot lies on no star line other than its own. In particular it is not a ring point.
\item For even $g$ let $c_g$ be the intersection of $a_g$ and $b_{g+10s}$. The $N$ points $c_g$ are finite and different, they lie on a circle with centre $O$, and $c_g$ lies on no axis and on no star line other than $a_g$ and $b_{g+10s}$.
\end{enumerate}
\end{lemma}
\begin{proof}
(i) An odd axis is the axis of no foot, so by~(a) every line of a star meets it in a ring point of this star. Two lines pass through each of these points, so there are $N/2$ of them for each star. An even axis contains the feet of two lines of each star, and hence $(N-2)/2$ ring points of each star. This gives at most $N$ ring points on an odd axis and $N-2$ on an even axis, and points that belong to both stars have been counted twice. Since $su=6^\circ$ and
\[ \frac{\cos18^\circ}{\cos54^\circ}=\frac{\cos36^\circ}{\cos60^\circ}=\frac{\cos60^\circ}{\cos72^\circ}=\ph, \]
the distance $\ph/\cos(ju)$ equals $1/\cos(iu)$ for $(j,i)=(3s,9s)$, $(6s,10s)$, $(10s,12s)$. In each pair $j$ and $i$ have the same parity. All normals are even, so in each case the ring points of the outer star at this distance, which lie in the directions $\equiv j\pmod2$, are those of the inner star. In the first case they lie on the odd axes, two on each, and in the other two cases on the even axes, again two on each. An odd axis also has the point at infinity in common. So at least three points on each odd axis and at least four on each even axis were counted twice.

(ii) A foot is the point where the line touches the circle of its star, so it lies on no other line of this star. The foot of $b_g$ has distance $1<\ph$ from $O$ and lies on no line of the outer star. Suppose that the foot of $a_g$ lies on a line of the inner star. This foot lies on an axis and has distance $\ph$ from $O$, so $\ph=1/\abs{\cos(tu)}$ for an integer $t$, and $2\cos(tu)=\pm2/\ph=\pm(\sqrt5-1)$. All conjugates of $2\cos(tu)$ are again of the form $2\cos\alpha$ and have absolute value at most $2$, but $\sqrt5-1$ has the conjugate $-\sqrt5-1$, a contradiction.

(iii) The normals of $a_g$ and $b_{g+10s}$ form an angle of $60^\circ$, so $c_g$ is finite. The rotation about $O$ by the angle $gu$ sends $c_0$ to $c_g$. As $c_0\ne O$, the $N$ points are different, and they lie on a circle about $O$. It remains to show that $c_0$ lies on no axis; then no $c_g$ lies on an axis, and the last claim follows from~(a). The coordinates $(x,y)$ of $c_0$ satisfy $x=\ph$ and $\frac12x+\frac{\sqrt3}2y=1$, so $y=(2-\ph)/\sqrt3$. With $\ph^2=\ph+1$ we get $x^2=\ph+1$ and $y^2=(5-3\ph)/3$. If $\theta$ is the direction angle of $c_0$, then
\[ 2\cos2\theta=2\,\frac{x^2-y^2}{x^2+y^2}=2\cdot\frac{(6\ph-2)/3}{8/3}=\frac{3\ph-1}2=\frac{1+3\sqrt5}4 . \]
The norm of this number is $(1-45)/16=-11/4$, so it is not an algebraic integer. Hence $\theta$ is not a rational multiple of $\pi$, and $c_0$ lies on no axis.
\end{proof}

\subsection{The point set}
Let $S_0$ be the union of the following sets:
\begin{enumerate}[label=(P\arabic*),leftmargin=3.2em,itemsep=1pt,topsep=4pt]
\item the centre $O$, all ring points, and the points $I_k$ with $k$ even;
\item the feet of the lines $a_g$ with $g=0,2,4,\dots,N$, and the foot of $b_N$;
\item the points $c_g$ with $g=N+2,N+4,\dots,2N-2$.
\end{enumerate}
Axis $0$ contains three of the feet in~(P2), those of $a_0$, $a_N$ and $b_N$, and every other even axis contains exactly one. There are $15s-1=N/2-1$ points in~(P3).

Let $G$ be the finite set of lines that consists of all axes, all star lines, $\Linf$, and all lines through two points of $S_0$. Only finitely many finite points belong to $S_0$ or lie on two lines of $G$. So we can choose three different lines $h_1,h_2,h_3$ parallel to axis $0$ that contain none of these points. Then
\begin{equation}\label{eq:h}
\text{every finite point of }h_i\text{ lies on at most one line of }G\text{ and is not in }S_0 .
\end{equation}
The lines $h_i$ do not belong to $G$. Indeed, $h_i$ meets axis $1$ in a finite point, and if $h_i$ were in $G$, this point would lie on two lines of $G$. Each $h_i$ passes through $I_0$. We add to $S_0$
\begin{enumerate}[label=(P\arabic*),leftmargin=3.2em,itemsep=1pt,topsep=4pt,start=4]
\item the intersections of $h_1$ and $h_2$ with all axes $k\ne0$, and those of $h_3$ with all even axes $k\ne0$;
\item the intersections of $h_3$ with the lines $b_g$ for all even $g$ with $10s\le g\le40s$ and $g\ne30s$;
\item finally, on every axis that contains fewer than $N$ points so far, finite points that raise this number to $N$. They are added one after another, and each is chosen outside $h_1,h_2,h_3$, outside all lines of $G$ except its axis, and outside all lines except its axis that pass through two points chosen before.
\end{enumerate}
Let $S$ be the resulting set. The points in~(P5) are finite, since $b_g$ is parallel to axis $g+N/2$, which is odd. By~\eqref{eq:h} they lie on no axis, and there are $15s=N/2$ different ones.

Before step~(P6) no axis contains more than $N$ points. Axis $0$ contains $O$, at most $N-6$ ring points, $I_0$ and three feet, together at most $N-1$. Any other even axis contains $O$, at most $N-6$ ring points, its point at infinity, one foot and three points of~(P4), together at most $N$. An odd axis contains $O$, at most $N-3$ ring points with the point at infinity included, and two points of~(P4), together at most $N$. The points of (P3) and~(P5) lie on no axis. So in $S$ every axis contains exactly $N$ points, one of them $O$, and
\[ \abs S=1+N(N-1)+\Bigl(\frac N2-1\Bigr)+\frac N2=N^2=n^2 . \]

\subsection{The lines}
\begin{proposition}\label{fam30lines}
Each of the following $3n+4$ lines contains exactly $n$ points of $S$: the $N$ axes, the $2N$ star lines, the line $\Linf$, and $h_1,h_2,h_3$.
\end{proposition}
\begin{proof}
The axes were treated above. The line $\Linf$ contains the $N$ points $I_k$, and all other points of $S$ are finite.

By~\eqref{eq:h} and the choice in~(P6), the points of $S$ on $h_i$ are $I_0$ and the points of (P4) and~(P5) that were defined with $h_i$; the points defined with another $h_j$ are finite and lie on a parallel line. So $h_1$ and $h_2$ contain $1+(N-1)=N$ points each, and $h_3$ contains $1+(N/2-1)+N/2=N$ points.

Let $\ell$ be a star line. By~(a) it contains $N-1$ ring points of its own star, one on every axis except the axis of its foot. A further point of $S$ on $\ell$ that lies on an axis must therefore be the foot of $\ell$. The points of $S$ that lie on no axis are those of (P3) and~(P5). By Lemma~\ref{fam30rings}(iii) and~\eqref{eq:h}, a point $c_g$ lies on $a_g$ and $b_{g+10s}$ only, and a point of (P5) lies on its line $b_g$ and on no other star line. The foot of $\ell$ belongs to $S$ only if it is listed in~(P2): by Lemma~\ref{fam30rings}(ii) it is not a ring point, it is not at infinity, and the points of (P4) and~(P6) lie on no star line. So it remains to verify that for each star line exactly one of the following holds: its foot is listed in~(P2), it contains a point of~(P3), or it contains a point of~(P5) that was defined with it.
\begin{itemize}[leftmargin=1.6em,itemsep=1pt,topsep=3pt]
\item The line $a_g$ with $0\le g\le N$ contains its foot, and $c_g\notin S$. For $N<g<2N$ it contains $c_g$, and its foot is not in $S$.
\item The line $b_g$ contains $c_{g-10s}$, and this point belongs to $S$ exactly when $N<g-10s<2N$ for a suitable representative of $g$, that is, when $g$ is congruent modulo $2N=60s$ to a number strictly between $40s$ and $70s$. The other even directions are those with $10s\le g\le40s$. Of these lines, $b_{30s}=b_N$ contains its foot, and the others contain their intersection with $h_3$ from~(P5). No other foot of an inner line is in $S$.
\end{itemize}
Hence every star line contains exactly $N$ points of $S$. The number of lines is $N+2N+1+3=3n+4$.
\end{proof}

\subsection{All other lines}
\begin{proof}[Proof of Theorem \ref{even2}(a)]
It remains to show that a line $\ell$ that is not one of the $3n+4$ lines contains at most $n$ points of $S$.

If $\ell$ contains a point of~(P6), consider the one that was chosen last. It lies on no line, except its axis, through two points chosen before. So $\ell$ contains at most two points of $S$.

Suppose that $\ell$ contains no point of~(P6) and at most one point of $S_0$. All other points of $S$ lie on $h_1\cup h_2\cup h_3$, so $\ell$ contains at most $1+3=4$ points.

Suppose finally that $\ell$ contains no point of~(P6) and at least two points of $S_0$. Then $\ell\in G$. A point of (P4) or~(P5) lies on some $h_i$ and on an axis or a star line, which is a line of $G$ different from $\ell$. By~\eqref{eq:h} it does not lie on $\ell$. So all points of $S$ on $\ell$ belong to $S_0$. If $O\in\ell$, then $\ell$ contains no other point of the axes, and the points $c_g$ lie on a circle, so $\ell$ contains at most $1+2$ points. If $O\notin\ell$, then $\ell$ contains at most $2(N+1)/3$ ring points by Lemma~\ref{poly}, applied to both stars. It contains at most one point $I_k$ with $k$ even, at most two feet of outer lines and one foot of an inner line, and at most two points $c_g$. Therefore
\[ \abs{\ell\cap S}\le\frac{2(N+1)}3+6\le N=n . \]
The last inequality holds for $N\ge20$. A projective map makes all points of $S$ finite.
\end{proof}

\begin{example}[The case $n=30$]
Here $s=1$ and $u=6^\circ$. The two stars have $765$ ring points, namely $27$ on each of the $15$ odd axes, with the point at infinity included, and $24$ on each of the $15$ even axes. The set has $900$ points, and $94$ lines contain exactly $30$ of them. Only one point of (P6) is needed, and it lies on axis $0$.
\end{example}

\section{Proof of Theorem \ref{mod3}}\label{sec:mod3}
\subsection{The dual statement}
We construct in the real projective plane a set $\mathcal L$ of $n^2$ lines and a set $\mathcal R$ of $3n+4$ points such that
\begin{enumerate}[label=(D\arabic*),leftmargin=3.2em,itemsep=1pt,topsep=4pt]
\item every point of $\mathcal R$ lies on exactly $n$ lines of $\mathcal L$;
\item no point of the plane lies on more than $n$ lines of $\mathcal L$.
\end{enumerate}
A polarity turns $\mathcal L$ into $n^2$ points and $\mathcal R$ into $3n+4$ lines with exactly $n$ of these points, and no line contains more. A projective map makes the $n^2$ points finite.

Throughout, $N=n+3$. In both cases of the theorem $6\mid N$, and we put
\[ N=6m,\qquad u=\frac{\pi}{N}=\frac{30^\circ}m . \]
If $n\equiv3\pmod{12}$, then $m$ is odd and $m\ge3$. If $n\equiv57\pmod{60}$, then $m=10s$ with $s\ge1$. The multiples $m,2m,\dots,6m$ of $u$ are $30^\circ,60^\circ,\dots,180^\circ$.

\subsection{Two polygons and their chords}
For $i$ modulo $N$ let
\[ a_i=(\cos2iu,\ \sin2iu),\qquad b_i=(1+\cos2iu,\ \sin2iu). \]
The points $a_i$ form a regular $N$-gon $A$ on the unit circle with centre $O_A=(0,0)$, and the points $b_i$ form a regular $N$-gon $B$ on the unit circle with centre $O_B=(1,0)$. We call the points of $A\cup B$ \emph{star points}. The two circles meet in $(\frac12,\pm\frac12\sqrt3)$, so $A$ and $B$ have exactly the two points
\[ a_m=b_{2m},\qquad a_{5m}=b_{4m} \]
in common. We call them the \emph{shared points}; there are $2N-2$ star points. Moreover,
\[ O_A=b_{3m},\qquad O_B=a_0 , \]
so both centres are star points.

For $T$ modulo $N$, \emph{class} $T$ consists of all finite lines whose normal has direction $\pm Tu$, and $I_T$ is their common point at infinity. The points $I_T$ are different. With the representative $0\le T<N$, a line of class $T$ has an equation $x\cos Tu+y\sin Tu=c$, and we call $c$ its \emph{offset}. The line $a_ia_j$ with $i\ne j$ belongs to class $i+j$, the tangent of the circle at $a_i$ to class $2i$, and the same holds for $B$. We call these classes $2i$ the \emph{tangent classes} of $a_i$ and $b_i$. As $N$ is even, the parity of a class is well defined.

A \emph{chord} is a line that contains two points of $A$ or two points of $B$. Let $D_T$ be the set of all chords in class $T$. The chords of $A$ in class $T$ join the points in the directions $(T\pm k)u$. Hence the offsets of the chords of $A$ and of the chords of $B$ in class $T$ are the numbers
\begin{equation}\label{eq:off}
\cos ku\qquad\text{and}\qquad\cos Tu+\cos lu\qquad(0<k,l<N,\ k\equiv l\equiv T\!\!\pmod2),
\end{equation}
respectively. More generally, $k$ and $l$ may be any integers $\equiv T\pmod 2$ that are not multiples of $N$. For odd $T$ there are $N/2$ chords of each polygon, and for even $T$ there are $N/2-1$. If $X_T$ is the number of offsets that occur in both lists of~\eqref{eq:off}, then
\begin{equation}\label{eq:dt}
\abs{D_T}=\begin{cases}N-X_T,&T\text{ odd},\\N-2-X_T,&T\text{ even}.\end{cases}
\end{equation}

The reflection $\sigma\colon(x,y)\mapsto(1-x,y)$ maps $a_i$ to $b_{3m-i}$, exchanges $A$ and $B$, and maps $D_T$ to $D_{-T}$. The half-turn $\eta\colon(x,y)\mapsto(1-x,-y)$ about the point $M=(\frac12,0)$ maps $a_i$ to $b_{i+3m}$, exchanges $A$ and $B$, and maps $D_T$ to itself. Both maps permute the shared points.

\begin{lemma}\label{offs}
Let $0<T<N$ and $t=Tu$. The following numbers are common offsets in class $T$:
\begin{enumerate}[label=(\roman*),leftmargin=2.6em,itemsep=1pt,topsep=3pt]
\item $\cos(t-60^\circ)$ and $\cos(t+60^\circ)$, if $T\ne2m,4m$;
\item $0$ and $\cos t$, if $T\equiv m\pmod2$.
\end{enumerate}
The two numbers in {\normalfont(i)} are different. If $T$ is not a multiple of $m$, the four numbers are different. In class $0$ the number $\frac12$ is a common offset.
\end{lemma}
\begin{proof}
We use~\eqref{eq:off} and
\begin{gather*}
\cos(t-60^\circ)=\cos t+\cos(t-120^\circ),\qquad \cos(t+60^\circ)=\cos t+\cos(t+120^\circ),\\
0=\cos t+\cos(180^\circ-t),\qquad \cos t=\cos t+\cos90^\circ .
\end{gather*}
So we need $(k,l)=(T\mp2m,\,T\mp4m)$ in the first line, and $(k,l)=(3m,\,N-T)$ and $(T,\,3m)$ in the second. In the first line $k\equiv l\equiv T$, and one of these numbers is a multiple of $N$ only if $T\in\{2m,4m\}$, or if $T=0$, which is excluded. In the second line the parities are right if $T\equiv m\pmod 2$, and no number is a multiple of $N$. For $T=0$ we take $(k,l)=(-2m,-4m)$, which gives $\cos60^\circ=\frac12$.

The difference of the numbers in (i) is $2\sin t\sin60^\circ\ne0$. For $0^\circ<t<180^\circ$, $\cos(t-60^\circ)$ equals $0$ only for $t=150^\circ$ and $\cos t$ only for $t=30^\circ$; $\cos(t+60^\circ)$ equals $0$ only for $t=30^\circ$ and $\cos t$ only for $t=150^\circ$; and $\cos t=0$ only for $t=90^\circ$. All these angles are multiples of $mu$.
\end{proof}

\begin{lemma}\label{degs}
Let $P$ be a star point, and exclude the points $O_A$, $O_B$ if $m$ is even.
\begin{enumerate}[label=(\alph*),leftmargin=2.4em,itemsep=1pt,topsep=3pt]
\item If $P$ is not shared, then $P$ lies on exactly one line of $D_T$ for each $T$ except its tangent class, and on no line of $D_T$ if $T$ is its tangent class.
\item If $P$ is shared, then $P$ lies on exactly one line of $D_T$ for every $T$.
\end{enumerate}
If $m$ is even, then $O_A$ and $O_B$ also lie on exactly one line of $D_T$ for every $T$.
\end{lemma}
\begin{proof}
Exactly one line of class $T$ passes through $P$. Let $P=a_i$. If $T\not\equiv2i$, this line contains the point $a_{T-i}\ne a_i$ and belongs to $D_T$. Now let $T\equiv2i$ with $0\le T<N$. Then $T$ is even, and the line is the tangent at $a_i$. Its offset $e$ is $1$ or $-1$, since $2iu\equiv Tu\pmod{180^\circ}$, and it contains no other point of $A$. So it belongs to $D_T$ if and only if
\begin{equation}\label{eq:tan}
e=\cos Tu+\cos lu\qquad\text{for some even $l$ with }0<l<N .
\end{equation}

If $T=0$, then $\cos lu=e-1\in\{0,-2\}$. Hence $e=1$ and $l=3m$, which is possible if and only if $m$ is even. In this case $P=a_0=O_B$.

Let $T\ne0$, let $\omega=\cos u+\sqrt{-1}\,\sin u$, a primitive $2N$th root of unity, and let $q$ and $q'$ be the orders of $\omega^T$ and $\omega^l$. We have $q,q'\ge3$, since the two angles lie strictly between $0^\circ$ and $180^\circ$. We take the average of~\eqref{eq:tan} over the Galois group of $\mathbb Q(\omega)/\mathbb Q$. The sum of the primitive $q$th roots of unity is $\mu(q)$, where $\mu$ is the M\"obius function, so the average of $\cos Tu$ is $\mu(q)/\varphi(q)$, where $\varphi$ is Euler's function (in the other sections, the letter denotes the golden ratio). Thus
\[ e=\frac{\mu(q)}{\varphi(q)}+\frac{\mu(q')}{\varphi(q')} . \]
For $q=3,4,6$ the quotient $\mu(q)/\varphi(q)$ is $-\frac12$, $0$, $\frac12$, and for all other $q\ge3$ its absolute value is at most $\frac14$, because $\varphi(q)\ge4$. Hence either $e=1$ and $q=q'=6$, or $e=-1$ and $q=q'=3$. In the first case $Tu=60^\circ$ and $P$ is the point of $A$ in direction $60^\circ$, that is, $a_m$. In the second case $Tu=120^\circ$ and $P$ is the point in direction $120^\circ+180^\circ$, that is, $a_{5m}$. Both points are shared.

Conversely, the shared point $a_m=b_{2m}$ has the tangent class $2m$ as a point of $A$ and $4m$ as a point of $B$. These are different, so in every class the line through this point is a chord of $A$ or of $B$. The same holds for $a_{5m}=b_{4m}$, with the tangent classes $4m$ and $2m$. For the points of $B$ we apply $\sigma$.
\end{proof}

\subsection{Two tools}
\begin{lemma}\label{polyd}
A finite point that is not a star point lies on at most $(N+1)/3$ chords of $A$ and on at most $(N+1)/3$ chords of $B$.
\end{lemma}
\begin{proof}
This is Lemma~\ref{poly} in the dual form in which it was proved there: a finite point different from the centre and from the vertices of a regular $N$-gon lies on at most $(N+1)/3$ lines through two vertices. The centres $O_A$ and $O_B$ are star points.
\end{proof}

Suppose that a finite set of lines is given, and let $\mathcal G$ be the finite set of all points that lie on at least two of them. A line that is not in the set is \emph{generic} if it contains no point of $\mathcal G$, and \emph{generic through $p$}, for a given point $p$, if it passes through $p$ and contains no point of $\mathcal G$ other than $p$. Such lines exist, since only finitely many lines through $p$ are excluded. In both constructions below the last step consists in adding such lines one after another, and each addition refers to the set of all lines present at that moment. The points $p$ that are used are called \emph{prescribed}. Then
\begin{equation}\label{eq:gen}
\text{a non-prescribed point on an added line lies on at most two of the final lines,}
\end{equation}
because at most one line passed through it before the last added line through it was included. Moreover, an added line contains no point that was already on two lines, except its own prescribed point.

\subsection{The case $n\equiv3\pmod{12}$}
Now $m\ge3$ is odd. By~\eqref{eq:dt} and Lemma~\ref{offs},
\begin{equation}\label{eq:size1}
\begin{gathered}
\abs{D_T}\le N-4\ \text{ if $T$ is not a multiple of $m$},\\
\abs{D_0}\le N-3,\qquad \abs{D_{2m}},\abs{D_{4m}}\le N-2,\qquad \abs{D_{3m}}=N/2 .
\end{gathered}
\end{equation}
Indeed, $X_T\ge4$ if $T$ is odd and not a multiple of $m$, and $X_T\ge2$ if $T$ is even and not a multiple of $m$. In class $3m$ we have $\cos Tu=0$, so the two lists in~\eqref{eq:off} are the same.

\emph{Step 1.} We take the line $\Linf$ and all lines of $D_T$ for all $T\ne m,5m$. The two omitted classes are odd, and tangent classes are even. So by Lemma~\ref{degs} a star point lies on $N-3=n$ of these lines if it is not shared, and on $N-2=n+1$ if it is shared.

\emph{Step 2.} We delete the line $x=\frac12$. It belongs to $D_0$ and contains the two shared points and no other star point. Then we exchange chords of $A$: we delete the two chords
\[ a_1a_{2m-1},\qquad a_{3m+1}a_{5m-1}\qquad\text{of class }2m \]
and add the two chords
\[ a_{2m-1}a_{3m+1},\qquad a_1a_{5m-1}\qquad\text{of the omitted class }5m . \]
Finally we do the same with the images of these four chords under $\sigma$, which are chords of $B$. This deletes two chords in class $4m$ and adds two chords in the omitted class $m$. The four indices $1<2m-1<3m+1<5m-1$ are different from $m$ and $5m$, so none of the eight points involved is shared, and they are different.

\begin{lemma}\label{swap}
Each of the eight chords contains exactly two star points.
\end{lemma}
\begin{proof}
By the reflection $\sigma$ it suffices to show that the four chords of $A$ contain no point of $B$. Put
\[ c=\cos(60^\circ-2u),\qquad c'=\cos(30^\circ+2u),\qquad 0^\circ<u\le10^\circ . \]
The offsets of the four chords are $c$, $-c$, $c'$, $-c'$, in this order. The points of $B$ have the offsets $\frac12+\cos ju$ with $j$ even in class $2m$, and $-\frac12\sqrt3+\cos ju$ with $j$ odd in class $5m$. Since $c>\frac12$, we have $-c<-\frac12\le\frac12+\cos ju$. Since $c'\ge\cos50^\circ>0.6$, we have $c'>1-\frac12\sqrt3\ge-\frac12\sqrt3+\cos ju$. So the second and the third chord contain no point of $B$. For the other two we have to exclude
\begin{equation}\label{eq:sw}
c=\tfrac12+\cos ju\quad(j\text{ even})\qquad\text{and}\qquad -c'=-\tfrac12\sqrt3+\cos ju\quad(j\text{ odd}).
\end{equation}
Let $\omega=\cos u+\sqrt{-1}\,\sin u$, a primitive root of unity of order $12m$. As $m$ is odd, $3m+2$ is prime to $12m$, and there is an automorphism $\tau$ of $\mathbb Q(\omega)$ with $\tau(\omega)=\omega^{3m+2}$. Since $3mu=90^\circ$,
\[ \tau(\cos ju)=\cos(90^\circ j+2ju)=\begin{cases}(-1)^{j/2}\cos2ju,&j\text{ even},\\ -\sin(90^\circ j)\,\sin2ju,&j\text{ odd}.\end{cases} \]

Suppose that the first equation in~\eqref{eq:sw} holds. We have $c=\cos(2m-2)u$, and $m-1$ is even, so $\tau(c)=2c^2-1$. With $\cos ju=c-\frac12$ we get
\[ 2c^2-1=\tfrac12\pm\bigl(2(c-\tfrac12)^2-1\bigr). \]
The upper sign gives $c=\frac12$, and the lower sign gives $(c-1)(4c+2)=0$. Both are impossible, since $\frac12<c<1$.

Suppose that the second equation holds. Let $\varepsilon=\sin(90^\circ m)=\pm1$. From $\frac12\sqrt3=\cos mu$ and $c'=\cos(m+2)u$ we get $\tau(\frac12\sqrt3)=-\frac12\varepsilon\sqrt3$ and $\tau(c')=\varepsilon\sin(60^\circ+4u)$. So $\cos ju=\frac12\sqrt3-c'$ implies
\[ \abs{\sin2ju}=\tfrac12\sqrt3+\sin(60^\circ+4u)\ge\sqrt3>1 , \]
because $60^\circ<60^\circ+4u\le100^\circ$. This is impossible.
\end{proof}

Each of the eight points has lost one line and gained one line. So now every star point lies on exactly $n$ lines. By~\eqref{eq:size1} at most $N-4$ lines remain in each class $T\ne m,3m,5m$, and the classes $m$ and $5m$ contain two lines each.

\emph{Step 3.} We add generic lines through $I_T$, for each $T\ne m,3m,5m$, until class $T$ contains exactly $N-4$ lines, and then $3m-8\ge1$ generic lines. All star points and all points $I_T$ were on at least two lines after Step~2. So an added line contains none of them except its prescribed point. The number of lines is
\[ \abs{\mathcal L}=1+(N-3)(N-4)+\frac N2+4+(3m-8)=(N-3)(N-4)+(N-3)=n^2 . \]

\emph{Verification.} Let $\mathcal R$ consist of the $2N-2$ star points and the $N-3$ points $I_T$ with $T\ne m,3m,5m$. Then $\abs{\mathcal R}=3N-5=3n+4$. Each star point lies on exactly $n$ lines. Each $I_T$ in $\mathcal R$ lies on $\Linf$, on the $N-4$ lines of class $T$, and on no other line, that is, on $n$ lines. This proves (D1).

Let $P\notin\mathcal R$. All prescribed points belong to $\mathcal R$, so by~\eqref{eq:gen} we may assume that $P$ lies on no added generic line. If $P=I_{3m}$, then $P$ lies on $1+N/2<n$ lines, and any other $P$ on $\Linf$ lies on at most three lines. If $P$ is finite, then all lines of $\mathcal L$ through $P$ are chords. By Lemma~\ref{polyd} there are at most $2(N+1)/3\le N-3=n$ of them, since $N\ge18$. This proves (D2). \qed

\subsection{The case $n\equiv57\pmod{60}$: preparations}
Now $m=10s$, $N=60s$ and $u=3^\circ/s$. The points $a_i$ with $i=6s,10s,12s,15s,30s$ have the directions $36^\circ,60^\circ,72^\circ,90^\circ,180^\circ$. The shared points are $a_{10s}$ and $a_{50s}$, and $\eta(a_i)=b_{i+30s}$.

Since $m$ is even, the common offsets (ii) of Lemma~\ref{offs} now occur in the even classes. Put $t=Tu$. We claim that
\begin{equation}\label{eq:size2}
\abs{D_T}\le\begin{cases}
N-2,&T\text{ odd},\\
N-3,&t=0^\circ,\\
N-4,&t=30^\circ,150^\circ,\\
N-8,&t=36^\circ,72^\circ,108^\circ,144^\circ,\\
N-6,&\text{for all other even $T$ except $T=30s$},
\end{cases}
\qquad \abs{D_{30s}}=\frac N2-1 .
\end{equation}
For odd $T$, for $t=0^\circ$, and for all even $T$ that are not multiples of $m$ except those in the fourth line, this follows from~\eqref{eq:dt} and Lemma~\ref{offs}. If $t=30^\circ$ or $150^\circ$, the lemma gives the two common offsets $0$ and $\cos t$. If $t=90^\circ$, the lists in~\eqref{eq:off} are the same. In the remaining cases we use $\cos36^\circ-\cos72^\circ=\frac12$. All multiples of $12^\circ$ are even multiples of $u$. For $t=36^\circ$, the equations
\[ \cos72^\circ=\cos36^\circ+\cos120^\circ,\qquad \cos60^\circ=\cos36^\circ+\cos108^\circ \]
give two common offsets besides $\cos24^\circ,\cos96^\circ,0,\cos36^\circ$. For $t=72^\circ$,
\[ \cos36^\circ=\cos72^\circ+\cos60^\circ,\qquad \cos120^\circ=\cos72^\circ+\cos144^\circ \]
give two common offsets besides $\cos12^\circ,\cos132^\circ,0,\cos72^\circ$. For $t=60^\circ$ we have the four common offsets $0$ and $\cos60^\circ$ from (ii), $\cos36^\circ=\cos60^\circ+\cos72^\circ$ and $\cos108^\circ=\cos60^\circ+\cos144^\circ$. The reflection $\sigma$ gives the cases $t=108^\circ,144^\circ,120^\circ$.

\begin{lemma}\label{oddch}
Let $T$ be odd. A chord of $A$ in class $T$ that contains no shared point contains no point of $B$, and a chord of $B$ in class $T$ that contains no shared point contains no point of $A$.
\end{lemma}
\begin{proof}
The half-turn $\eta$ exchanges the two statements, so we prove the first. Suppose that a chord of $A$ in class $T$ contains a point of $B$. The tangent classes are even, so the chord contains two points of $B$. By~\eqref{eq:off}, $\cos ku=\cos Tu+\cos lu$ with $k$ and $l$ odd. Put $z=\cos u+\sqrt{-1}\,\sin u$, a primitive root of unity of order $120s$. Then
\begin{equation}\label{eq:z}
z^k+z^{-k}=z^T+z^{-T}+z^l+z^{-l} .
\end{equation}
The number $z^4$ has order $30s$, and $\varphi(120s)=4\varphi(30s)$ because $30s$ is even. So $z$ has degree $4$ over $\mathbb Q(z^4)$, and $1,z,z^2,z^3$ are linearly independent over this field. All exponents in~\eqref{eq:z} are odd, and exactly one of $k,-k$ is $\equiv1\pmod4$; the same holds for $T$ and $l$. The terms with exponents $\equiv1\pmod4$ therefore give an equation of their own,
\[ z^{k'}=z^{T'}+z^{l'},\qquad k'=\pm k,\ T'=\pm T,\ l'=\pm l . \]
If a sum of two complex numbers of absolute value $1$ has absolute value $1$, then the angle between each of them and the sum is $60^\circ$. Hence $k'u\equiv T'u\pm60^\circ$, and the offset of the chord is $\cos ku=\cos(Tu+60^\circ)$ or $\cos(Tu-60^\circ)$. These are the offsets of the points $a_{5m}$ and $a_m$ in class $T$. So the chord contains a shared point.
\end{proof}

\begin{lemma}\label{thruM}
Let $i\not\equiv0,10s,30s,50s\pmod N$. The line $a_ib_{i+30s}$ passes through $M$, belongs to no class, and contains no other star point.
\end{lemma}
\begin{proof}
Since $b_{i+30s}=\eta(a_i)$, the point $M$ is the midpoint of the two points. We identify the plane with $\mathbb C$ and let $w$ be the number $a_i$. Then $b_{i+30s}-a_i=1-2w$. Suppose that the line belongs to a class. Then its angle is a rational multiple of $180^\circ$, and
\[ q=\frac{1-2w}{1-2\overline w} \]
is a root of unity. From $1-2w=q(1-2\overline w)$ we get $(q-1)/2=q\overline w-w$, so $(q-1)/2$ is an algebraic integer. All its conjugates have absolute value at most $1$. If $q\ne1$, their product is a nonzero integer. Then all of them have absolute value $1$, and $\abs{q-1}=2$ gives $q=-1$. If $q=1$, then $w$ is real and $i\in\{0,30s\}$. If $q=-1$, then $w+\overline w=1$ and $i\in\{10s,50s\}$. Both were excluded.

A third star point on the line would make it a line through two points of $A$ or of $B$, and such a line belongs to a class.
\end{proof}

\subsection{The case $n\equiv57\pmod{60}$: which chords to delete}
Let $\Gamma$ be the following set of $30s-2$ pairs of indices modulo $N$. We start with the $30s$ pairs $\{i,i+1\}$, $15s\le i<45s$. Their sums $2i+1$ represent every odd residue modulo $N$ once. We remove the pairs $\{30s-1,30s\}$ and $\{30s,30s+1\}$, whose sums are $-1$ and $1$, and replace five pairs by pairs with the same sum:
\begin{equation}\label{eq:rep}
\begin{aligned}
\{25s,\,25s+1\}&\to\{-6s,\,56s+1\}, & \{35s-1,\,35s\}&\to\{6s,\,4s-1\},\\
\{36s,\,36s+1\}&\to\{12s,\,1\}, & \{24s-1,\,24s\}&\to\{-12s,\,-1\},\\
\{27s,\,27s+1\}&\to\{0,\,54s+1\}.
\end{aligned}
\end{equation}
So $\Gamma$ contains exactly one pair with sum $T$ for each odd $T\ne\pm1$. No pair of $\Gamma$ contains $10s$ or $50s$.

Let $d(i)$ be the number of pairs of $\Gamma$ that contain $i$. The initial pairs give the value $2$ for $15s<i<45s$, the value $1$ for $i=15s,45s$, and $0$ otherwise. The changes lower it by $2$ at $30s$ and by $1$ at the twelve indices
\begin{equation}\label{eq:low}
25s,\ 35s,\quad 25s+1,\ 35s-1,\ 36s,\ 36s+1,\ 24s-1,\ 24s,\ 27s,\ 27s+1,\ 30s-1,\ 30s+1 ,
\end{equation}
which are different, different from $30s$, and strictly between $15s$ and $45s$. They raise it from $0$ to $1$ at the ten indices on the right sides of~\eqref{eq:rep}, which are different and lie outside $[15s,45s]$ modulo $N$.

Let $U$ consist of all $i$ with $15s<i<45s$ except $25s,30s,35s$, and of the four indices $\pm6s,\pm12s$. Then $\abs U=(30s-1)-3+4=30s$. We put
\[ r(i)=d(i)-[i\in U]-[i=0] , \]
where a bracket is $1$ if the condition holds and $0$ otherwise. This gives $r(i)=0$ at $30s$, at the last ten indices of~\eqref{eq:low}, at $0,\pm6s,\pm12s$, and wherever $d(i)=0$. At all other indices of $[15s,45s]$, among them $15s$, $25s$, $35s$ and $45s$, and at the five indices $56s+1,\ 4s-1,\ 1,\ -1,\ 54s+1$ we get $r(i)=1$. Let $W$ be the set of all $i$ with $r(i)=1$. Then
\[ \abs W=(30s+1)-11+5=30s-5 , \]
and $W$ contains none of $0,10s,30s,50s$.

\subsection{The case $n\equiv57\pmod{60}$: the set of lines}
\begin{enumerate}[label=\emph{Step \arabic*.},leftmargin=0pt,itemindent=3.6em,labelsep=.5em,itemsep=3pt,topsep=4pt]
\item We take $\Linf$ and all lines of $D_T$ for all $T\ne\pm1$. By Lemma~\ref{degs} the shared points, $O_A$ and $O_B$ lie on $N-2$ of these lines, and all other star points on $N-3$, since their tangent classes are even and hence among the $N-2$ classes used.
\item We delete the line $x=\frac12$, which contains the two shared points and no other star point. For each pair $\{i,j\}$ in $\Gamma$ we delete the chord $a_ia_j$ and its image $b_{i+30s}b_{j+30s}$ under $\eta$. Both belong to class $i+j$, which is odd and different from $\pm1$. They contain no shared point. So by Lemma~\ref{oddch} they are different and contain no further star points.
\item For each $i\in U$ we add the tangent of the circle of $A$ at $a_i$ and its image under $\eta$, the tangent of the circle of $B$ at $b_{i+30s}$. Both belong to class $2i$. Since $a_i$ is neither shared nor $O_B$, the tangent at $a_i$ is not a chord by Lemma~\ref{degs}. If it contained a point of $B$, it would touch the circle of $B$ there, because it is not a chord. A common tangent of class $2i$ of the two circles is one of the lines $y=\pm1$, and then $i\in\{15s,45s\}$, which is impossible. So the tangent contains no star point except $a_i$, and its image contains none except $b_{i+30s}$. Hence the $2\abs U$ added lines are different.
\item For each $i\in W$ we add the line $a_ib_{i+30s}$. By Lemma~\ref{thruM} these are $30s-5$ different lines, they are not among the lines above, and each contains exactly two star points.
\item We add generic lines through $I_T$, for each $T\ne\pm1,30s$, until class $T$ contains exactly $N-4$ lines, and then two generic lines.
\end{enumerate}

\emph{The classes before Step 5.} We show that each class $T\ne\pm1,30s$ contains at most $N-4$ lines before Step~5. For odd $T$ the number is at most $(N-2)-2$. For $T=0$ it is at most $(N-3)-1$, since $0,30s\notin U$. Let $T\ne0,30s$ be even. The indices $i$ with $2i\equiv T$ are two indices that differ by $30s$. Each of them that lies in $U$ gives two tangents.
\begin{itemize}[leftmargin=1.6em,itemsep=1pt,topsep=3pt]
\item For $t=30^\circ,150^\circ$ the indices are $5s,35s$ and $25s,55s$. None is in $U$, and the number is at most $N-4$.
\item For $t=36^\circ,72^\circ,108^\circ,144^\circ$ they are $6s,36s$; $12s,42s$; $18s,48s$; and $24s,54s$. Four tangents are added, and the number is at most $(N-8)+4$.
\item For all other $T$, exactly one of the two indices lies strictly between $15s$ and $45s$, and the other one is not in $U$. So the number is at most $(N-6)+2$.
\end{itemize}
Class $30s$ belongs to the indices $15s,45s\notin U$ and contains $N/2-1$ lines.

\emph{The number of lines.} All star points, all $I_T$ with $T\ne\pm1$, and $M$ lie on at least two lines before Step~5. So a line added in Step~5 contains none of these points except its prescribed one. Therefore
\[ \abs{\mathcal L}=1+(N-3)(N-4)+\Bigl(\frac N2-1\Bigr)+\Bigl(\frac N2-5\Bigr)+2=(N-3)^2=n^2 . \]

\emph{Proof of {\normalfont(D1)}.} Let $\mathcal R$ consist of the $2N-2$ star points and the $N-3$ points $I_T$ with $T\ne\pm1,30s$. Again $\abs{\mathcal R}=3N-5=3n+4$. A shared point lost one line in Step~2 and gained none, so it lies on $N-3$ lines. If $a_i$ is not shared, it lies on
\[ (N-3)+[i=0]-d(i)+[i\in U]+[i\in W]=N-3-r(i)+[i\in W]=N-3 \]
lines. By the half-turn $\eta$, the same holds for the points of $B$. Each $I_T$ in $\mathcal R$ lies on $\Linf$ and on the $N-4$ lines of class $T$, and on no other line, since the lines of Step~4 belong to no class.

\emph{Proof of {\normalfont(D2)}.} Let $P\notin\mathcal R$. By~\eqref{eq:gen} we may assume that $P$ lies on no line of Step~5. All lines of Step~4 pass through $M$.
\begin{itemize}[leftmargin=1.6em,itemsep=2pt,topsep=3pt]
\item Let $P\in\Linf$. If $P=I_{30s}$, it lies on $1+(N/2-1)$ lines. Otherwise it lies on $\Linf$ and on at most one line of Step~4.
\item Let $P=M$. A line of $\mathcal L$ through $M$ that belongs to a class is a chord or a tangent. So it contains a star point and, being invariant under $\eta$, it contains $a_i$ and $\eta(a_i)$ for some $i$. By Lemma~\ref{thruM}, $i\in\{0,10s,30s,50s\}$, and the line is $y=0$ or $x=\frac12$. The second line was deleted. So $M$ lies on at most $(N/2-5)+1<n$ lines.
\item Let $P$ be finite and different from $M$. Then $P$ lies on at most one line of Step~4, on at most two tangents of each circle, and, by Lemma~\ref{polyd}, on at most $2(N+1)/3$ chords. These are at most
\[ \frac{2(N+1)}3+5\le N-3=n \]
lines, since $N\ge60$. \qed
\end{itemize}

\begin{remark}
In almost every class, the line through a shared point is a chord of both polygons, and a diameter of one polygon is a chord of the other, because each centre is a vertex of the other polygon. These coincidences reduce the number of chords by about $3N$. The parity of $m$ decides in which classes the diameters help. For odd $m$ they help in the odd classes, where the number of chords is largest, and chords must be deleted in only three classes. For even $m$ they occur in the even classes, and two chords must be deleted in almost every odd class. The coincidences for $5\mid N$, which come from $\cos36^\circ-\cos72^\circ=\frac12$, are what we use to repair this in the case $60\mid N$.
\end{remark}

\section{Proof of Theorem \ref{even2}(b)}\label{sec:fam26}

Let $n\equiv26\pmod{60}$. For $n=26$ alone Proposition~\ref{comp} gives more, namely $3n+7$ lines.

We use the two polygons of Section~\ref{sec:mod3}, but now with $n+4$ vertices each. As there, it suffices to construct in the real projective plane a set $\mathcal L$ of $n^2$ lines and a set $\mathcal R$ of $3n+5$ points such that every point of $\mathcal R$ lies on exactly $n$ lines of $\mathcal L$ and no point of the plane lies on more than $n$ lines of $\mathcal L$.

\subsection{Notation and sizes of the classes}
Write $n=30s-4$ with $s\ge1$ odd, and put
\[ N=n+4=30s,\qquad m=5s,\qquad u=\frac\pi N=\frac{6^\circ}s . \]
Let the points $a_i$, $b_i$ (with $i$ modulo $N$), the polygons $A$ and $B$, the star points, the classes $T$ (with $T$ modulo $N$), the points $I_T$, the offsets and the sets $D_T$ be defined as in Section~\ref{sec:mod3} for this $N=6m$. Lemmas~\ref{offs}, \ref{degs} and~\ref{polyd} and the relations~\eqref{eq:off}, \eqref{eq:dt} and~\eqref{eq:gen} do not depend on the relation between $N$ and $n$, so we may use them. Here $m$ is odd. The shared points are
\[ a_{5s}=b_{10s},\qquad a_{25s}=b_{20s}, \]
and the centres are $O_A=b_{15s}$ and $O_B=a_0$. The point $a_{15s}=(-1,0)$ is not shared.

We call the classes $0$, $10s$, $15s$, $20s$ \emph{poor}. Let $K$ be the set of the other $N-4=n$ classes, and let $F=\{6s,12s,18s,24s\}\subset K$.

\begin{lemma}\label{f26size}
We have $\abs{D_{15s}}=N/2$. For $T\in K$,
\[ \abs{D_T}\le\begin{cases}N-2,&T=5s,25s,\\ N-6,&T\in F,\\ N-4,&\text{otherwise}.\end{cases} \]
\end{lemma}
\begin{proof}
In class $15s$ we have $\cos Tu=0$, so the two lists in~\eqref{eq:off} are the same and have $N/2$ elements. Let $T\in K$. By Lemma~\ref{offs} there are at least four common offsets if $T$ is odd and $T\ne5s,25s$, and at least two in all other cases. With~\eqref{eq:dt} this proves the lemma for $T\notin F$. For $T\in F$ we need four common offsets. All multiples of $12^\circ=2su$ are even multiples of $u$. So for $Tu=36^\circ$ the equations
\[ \cos72^\circ=\cos36^\circ+\cos120^\circ,\qquad \cos60^\circ=\cos36^\circ+\cos108^\circ \]
give two common offsets besides $\cos24^\circ$ and $\cos96^\circ$, and for $Tu=72^\circ$ the equations
\[ \cos36^\circ=\cos72^\circ+\cos60^\circ,\qquad \cos120^\circ=\cos72^\circ+\cos144^\circ \]
give two besides $\cos12^\circ$ and $\cos132^\circ$. The reflection $\sigma$, which maps $D_T$ to $D_{-T}$, gives the cases $144^\circ$ and $108^\circ$.
\end{proof}

\subsection{The set of lines}
Let $T_0=5s-1$. This number is even, it is not poor, and it is not in $F$. Let $W$ be the set of all $i$ modulo $N$ that are divisible neither by $3s$ nor by $5s$. There are $10$ multiples of $3s$ and $6$ multiples of $5s$ modulo $30s$, and two of them, $0$ and $15s$, are multiples of both. So $\abs W=30s-14$. Moreover $W=-W$, and
\begin{equation}\label{eq:f26ex}
1,\quad-1,\quad20s-1,\quad10s+1=-(20s-1)
\end{equation}
are four different elements of $W$.

\begin{enumerate}[label=\emph{Step \arabic*.},leftmargin=0pt,itemindent=3.6em,labelsep=.5em,itemsep=3pt,topsep=4pt]
\item We take $\Linf$ and all lines of $D_T$ for all $T\in K$ and for $T=15s$.
\item In each class $T\in K$ we delete one line $r_T$, namely
\[ r_T=a_{15s}a_{T+15s}\quad(T\ne T_0),\qquad r_{T_0}=b_{5s}b_{-1}. \]
\item We delete two more lines in each of the classes $5s$ and $25s$:
\[ a_0a_{5s},\quad a_{10s}a_{25s}\quad\text{(class $5s$)},\qquad b_0b_{25s},\quad b_1b_{25s-1}\quad\text{(class $25s$)}. \]
\item We add the tangents of the circle of $A$ at the eight points $a_i$ with $3s\mid i$, $i\ne0,15s$. These are two tangents in each class of $F$.
\item We add the following $15s-5$ lines:
\begin{itemize}[leftmargin=1.6em,itemsep=1pt,topsep=2pt]
\item the $15s-9$ chords $a_ia_{-i}$, where $i\in W$ is none of the numbers~\eqref{eq:f26ex}, and the chord $b_1b_{-1}$, all in class $0$;
\item the chord $a_{-1}a_{10s+1}$ in class $10s$;
\item the two \emph{joins} $a_1b_{25s-1}$ and $a_{10s}b_{25s}$.
\end{itemize}
\item We add generic lines through $I_T$, for each $T\in K$, until class $T$ contains exactly $n-1$ lines.
\end{enumerate}

Step~6 is possible: before it, a class $T\in K$ contains, by Lemma~\ref{f26size}, at most $(N-4)-1$ lines, or $(N-2)-3$ if $T=5s,25s$, or $(N-6)-1+2$ if $T\in F$. This is at most $N-5=n-1$ in each case. Here we use that the lines deleted in Steps~2 and~3 are different, which is part of the next lemma.

\subsection{The star points on these lines}
\begin{lemma}\label{f26pts}
\begin{enumerate}[label=(\alph*),leftmargin=2.4em,itemsep=1pt,topsep=3pt]
\item The line $a_0a_{5s}$ contains exactly the star points $a_0,a_{5s},b_{25s}$, and the line $a_{10s}a_{25s}$ contains exactly $a_{10s},a_{25s},b_{15s}$.
\item Each other line mentioned in Steps~2, 3 and~5 contains only the two star points by which it is defined. Each tangent in Step~4 contains only its point of contact.
\item The joins belong to no class.
\item The lines deleted in Steps~2 and~3 are different, and the lines added in Steps~4 and~5 are different from each other and from all lines of Step~1.
\end{enumerate}
\end{lemma}
\begin{proof}
A line of class $T$ contains at most two points of each polygon. Its offset is $\cos ju$ with $j\equiv T\pmod2$ if it contains a point of $A$, and $\cos Tu+\cos lu$ with $l\equiv T\pmod2$ if it contains a point of $B$; here multiples of $N$ are allowed for $j$ and $l$, since the line may be a tangent.

(a) Both lines belong to class $5s$, since $35s\equiv5s$. In this class $b_{25s}$ is joined to $b_{10s}=a_{5s}$, and $b_{15s}$ to $b_{20s}=a_{25s}$. So each of the two lines contains two points of $A$ and two points of $B$, one of which is shared.

(b) \emph{The lines $r_T$, $T\ne T_0$.} Let $0<T<N$. The offset of $a_{15s}=(-1,0)$ is $-\cos Tu$. If $r_T$ contains a point of $B$, then $\cos lu=-2\cos Tu$ for some $l$. The number $2\cos Tu$ is an algebraic integer, and all its conjugates are, up to sign, conjugates of $\cos lu$, so they lie in $[-1,1]$. If it is not $0$, the product of its conjugates is a nonzero integer, so all of them are $\pm1$. Hence $2\cos Tu\in\{0,1,-1\}$ and $T\in\{15s,10s,20s\}$. These classes are poor, a contradiction.

\emph{Lines that miss a circle.} The offsets of $r_{T_0}$, $b_0b_{25s}$, $b_1b_{25s-1}$ and $b_1b_{-1}$ are
\begin{gather*}
\cos(30^\circ-u)+\cos(30^\circ+u)=\sqrt3\cos u>1,\qquad 2\cos150^\circ<-1,\\
\cos150^\circ+\cos(150^\circ-2u)<-1,\qquad 1+\cos2u>1,
\end{gather*}
because $0^\circ<u\le6^\circ$. So these lines contain no point of $A$.

\emph{The chords $a_ia_{-i}$.} Let $i\in W$, and suppose that the line $x=\cos2iu$ contains a point $b_j$. Then $\cos2iu=1+\cos2ju$. Let $q$ and $q'$ be the orders of the roots of unity with the angles $2iu$ and $2ju$. As in the proof of Lemma~\ref{degs}, averaging over the Galois group gives
\[ \frac{\mu(q)}{\ph(q)}=1+\frac{\mu(q')}{\ph(q')} , \]
where $\ph$ is again Euler's function. The quotient $\mu(q)/\ph(q)$ is $1,-1,-\frac12,0,\frac12$ for $q=1,2,3,4,6$, and otherwise its absolute value is at most $\frac14$. So there are three possibilities. If the two quotients are $1$ and $0$, then $i=0$. If they are $0$ and $-1$, then $\cos2ju=-1$ and $\cos2iu=0$, so $2i\equiv\pm15s\pmod{30s}$, which is impossible since $15s$ is odd. If they are $\frac12$ and $-\frac12$, then $2iu\equiv\pm60^\circ$ and $i\equiv\pm5s$. But $0,\pm5s\notin W$.

\emph{The chord $a_{-1}a_{10s+1}$.} It belongs to class $10s=2m$, where $\cos Tu=\frac12$, and its offset is $c=\cos(10s+2)u=\cos(60^\circ+2u)$. Thus $0<c<\frac12$. Suppose that it contains a point of $B$, so that $\cos ju=c-\frac12$ with $j$ even. We use an automorphism as in Lemma~\ref{swap}. Let $\omega=\cos u+\sqrt{-1}\,\sin u$, of order $12m$. As $m$ is odd, $3m+2$ is prime to $12m$, and there is an automorphism $\tau$ of $\mathbb Q(\omega)$ with $\tau(\omega)=\omega^{3m+2}$. Since $3mu=90^\circ$, we have $\tau(\cos ku)=(-1)^{k/2}\cos2ku$ for even $k$. For $k=2m+2$ the sign is $+$, so $\tau(c)=2c^2-1$, and we get
\[ 2c^2-1=\tfrac12\pm\bigl(2(c-\tfrac12)^2-1\bigr) . \]
The upper sign gives $c=\frac12$, and the lower sign gives $(c-1)(4c+2)=0$. Both are impossible.

\emph{The tangents.} Let $3s\mid i$, $i\ne0,15s$. Then $a_i$ is not shared, and its tangent is not a chord by Lemma~\ref{degs}. If it contained a point of $B$, it would therefore touch the circle of $B$ there. The common tangents of the two circles are $y=\pm1$. They belong to the odd class $15s$, whereas tangent classes are even.

\emph{The joins} contain two star points each. A third star point would make the join a line through two points of $A$ or two points of $B$, and such a line belongs to a class. So the claim follows from~(c).

(c) The lines of class $T$ have the direction $90^\circ+Tu=(15s+T)u$. So a line belongs to a class if and only if the angle between it and the $x$-axis is a multiple of $u$.

The join of $a_{10s}=(-\frac12,\frac12\sqrt3)$ and $b_{25s}=(\frac32,-\frac12\sqrt3)$ has slope $\tan\theta=-\frac12\sqrt3$. Hence $2\cos2\theta=2\,\dfrac{1-\frac34}{1+\frac34}=\dfrac27$. This is not an algebraic integer, so $\theta$ is not a rational multiple of $180^\circ$.

The join of $a_1=(\cos2u,\sin2u)$ and $b_{25s-1}=(1+\cos(60^\circ+2u),\,-\sin(60^\circ+2u))$. The differences of the coordinates are
\[ 1+\cos(60^\circ+2u)-\cos2u=1-S,\qquad -\sin(60^\circ+2u)-\sin2u=-\sqrt3\,S , \]
where $S=\sin(30^\circ+2u)$.
Since $\frac12<S<1$, the slope is negative and we can write it as $-\tan(60^\circ+\delta)$ with $-60^\circ<\delta<30^\circ$. Then $\sin(60^\circ+\delta)\,(1-S)=\sqrt3\,S\cos(60^\circ+\delta)$, that is,
\[ \sin(60^\circ+\delta)=2S\sin(120^\circ+\delta)=2\sin(30^\circ+2u)\cos(30^\circ+\delta)=\sin(60^\circ+2u+\delta)-\sin(\delta-2u) , \]
or
\begin{equation}\label{eq:f26join}
2\cos(60^\circ+u+\delta)\sin u=\sin(\delta-2u) .
\end{equation}
We claim that $2u<\delta<3u$. If $\delta\le2u$, then $60^\circ+u+\delta$ lies strictly between $0^\circ$ and $90^\circ$, since $60^\circ+3u\le78^\circ$. So the left side of~\eqref{eq:f26join} is positive, but the right side is not. If $3u\le\delta<30^\circ$, then $60^\circ<60^\circ+u+\delta<180^\circ$, so the left side is smaller than $\sin u$, while $u\le\delta-2u<90^\circ$ and the right side is at least $\sin u$. This proves the claim. As $60^\circ=10su$, the angle $60^\circ+\delta$ is not a multiple of $u$.

(d) By (a) and (b), no two of the lines deleted in Steps~2 and~3 contain the same star points. The tangents of Step~4 are not chords, and the lines of Step~1 other than $\Linf$ are. The chords of Step~5 belong to the classes $0$ and $10s$, which contain no line before Step~5, and the joins belong to no class. By (b) the lines of Step~5 contain different pairs of star points.
\end{proof}

\emph{The number of lines.} Before Step~6, every star point lies on at least two lines, and so does every $I_T$ with $T\in K$. So the lines added in Step~6 contain none of these points except the prescribed ones. Hence
\[ \abs{\mathcal L}=1+n(n-1)+\frac N2+(15s-5)=1+n(n-1)+(30s-5)=n(n-1)+n=n^2 . \]

\subsection{The rich points}
Let $\mathcal R$ consist of the $2N-3$ star points other than $a_{15s}$ and the $N-4$ points $I_T$ with $T\in K$. Then $\abs{\mathcal R}=3N-7=3n+5$.

Each $I_T$ with $T\in K$ lies on $\Linf$ and on the $n-1$ lines of class $T$, and on no other line, since the joins belong to no class. So it lies on exactly $n$ lines.

Now we consider the star points. In Step~1 we use the $N-3$ classes of $K\cup\{15s\}$. By Lemma~\ref{degs} a star point lies on one line of each of these classes, except its tangent class if it is not shared. Class $15s$ is odd and is not a tangent class. So after Step~1 a star point lies on $N-4=n$ lines, but on $n+1$ lines if it is shared or if its tangent class is $0$, $10s$ or $20s$. The points with $n+1$ lines are
\[ a_0,\ a_{5s},\ a_{10s},\ a_{15s},\ a_{20s},\ a_{25s},\qquad b_0,\ b_{5s},\ b_{15s},\ b_{25s} , \]
where $a_{5s}=b_{10s}$ and $a_{25s}=b_{20s}$ are the shared points.

In Step~2 the index $T+15s$ in $r_T$ runs through all residues except $15s$, $25s$, $0$, $5s$ (from the poor classes) and $20s-1$ (from $T_0$). So each point $a_i$ with any other index $i$ loses one line, and the points $b_{5s}$ and $b_{-1}$ lose one line. By Lemma~\ref{f26pts} the changes in the number of lines are the following.
\begin{center}\small\renewcommand{\arraystretch}{1.15}
\begin{tabular}{@{}lcccc@{}}
\toprule
point & Step 1 & Step 2 & Step 3 & Steps 4 and 5\\\midrule
$a_0,\ a_{5s},\ a_{25s}$ & $n+1$ & & $-1$ & \\
$a_{10s}$ & $n+1$ & $-1$ & $-1$ & $+1$ (join)\\
$a_{20s}$ & $n+1$ & $-1$ & & \\
$a_{20s-1}$ & $n$ & & & \\
$a_i$ with $3s\mid i$, $i\ne0,15s$ & $n$ & $-1$ & & $+1$ (tangent)\\
$a_1$ & $n$ & $-1$ & & $+1$ (join)\\
$a_{-1},\ a_{10s+1}$ & $n$ & $-1$ & & $+1$ (class $10s$)\\
$a_i$ for the other $i\in W$ & $n$ & $-1$ & & $+1$ (class $0$)\\\midrule
$b_0,\ b_{15s}$ & $n+1$ & & $-1$ & \\
$b_{5s}$ & $n+1$ & $-1$ & & \\
$b_{25s}$ & $n+1$ & & $-2$ & $+1$ (join)\\
$b_1$ & $n$ & & $-1$ & $+1$ (class $0$)\\
$b_{-1}$ & $n$ & $-1$ & & $+1$ (class $0$)\\
$b_{25s-1}$ & $n$ & & $-1$ & $+1$ (join)\\
all other unshared $b_i$ & $n$ & & & \\
\bottomrule
\end{tabular}
\end{center}
The table contains every star point except $a_{15s}$, since an index $i\ne0,15s$ is a multiple of $3s$, one of $5s,10s,20s,25s$, or an element of $W$. In every row the sum is $n$. So every point of $\mathcal R$ lies on exactly $n$ lines of $\mathcal L$.

\subsection{All other points}
Let $P\notin\mathcal R$. All prescribed points belong to $\mathcal R$, so by~\eqref{eq:gen} we may assume that $P$ lies on no line of Step~6.
\begin{itemize}[leftmargin=1.6em,itemsep=2pt,topsep=3pt]
\item Let $P=a_{15s}$. Its tangent class is $0$. After Step~1 it lies on one line of each class in $K\cup\{15s\}$. In Step~2 it loses the lines $r_T$ for all $T\in K$ except $T_0$, and in Steps~3--5 nothing changes at $P$. So $P$ lies on two lines.
\item Let $P\in\Linf$. The point $I_{15s}$ lies on $1+15s$ lines, $I_0$ on $1+(15s-8)$, $I_{10s}$ on two and $I_{20s}$ on one. Any other $P$ lies on $\Linf$ and at most on the two joins. All these numbers are at most $30s-4=n$.
\item Let $P$ be finite and not a star point. By Lemma~\ref{polyd} it lies on at most $(N+1)/3$ chords of each polygon. All other finite lines of $\mathcal L$ through $P$ are tangents of the circle of $A$, at most two, or joins, at most two. Since $N\ge30$, their number is at most
\[ \frac{2(N+1)}3+4\le N-4=n . \]
\end{itemize}
So no point lies on more than $n$ lines of $\mathcal L$, and Theorem~\ref{even2}(b) is proved. \qed

\begin{remark}
In comparison with Section~\ref{sec:mod3}, each polygon has one more vertex for the same $n$, and one vertex, $a_{15s}$, is not rich. It absorbs one deleted chord in almost every class, so that each deletion costs only one further incidence at a star point. The poor classes $0$ and $10s$ then supply chords that repair two star points each. The coincidences from $\cos36^\circ-\cos72^\circ=\frac12$ in the four classes of $F$ make room for the eight tangents. This is where $5\mid N$ is used.
\end{remark}

\section{Thirty-six points, by hand}
\begin{figure}[t]\centering
\includegraphics[width=.8\textwidth]{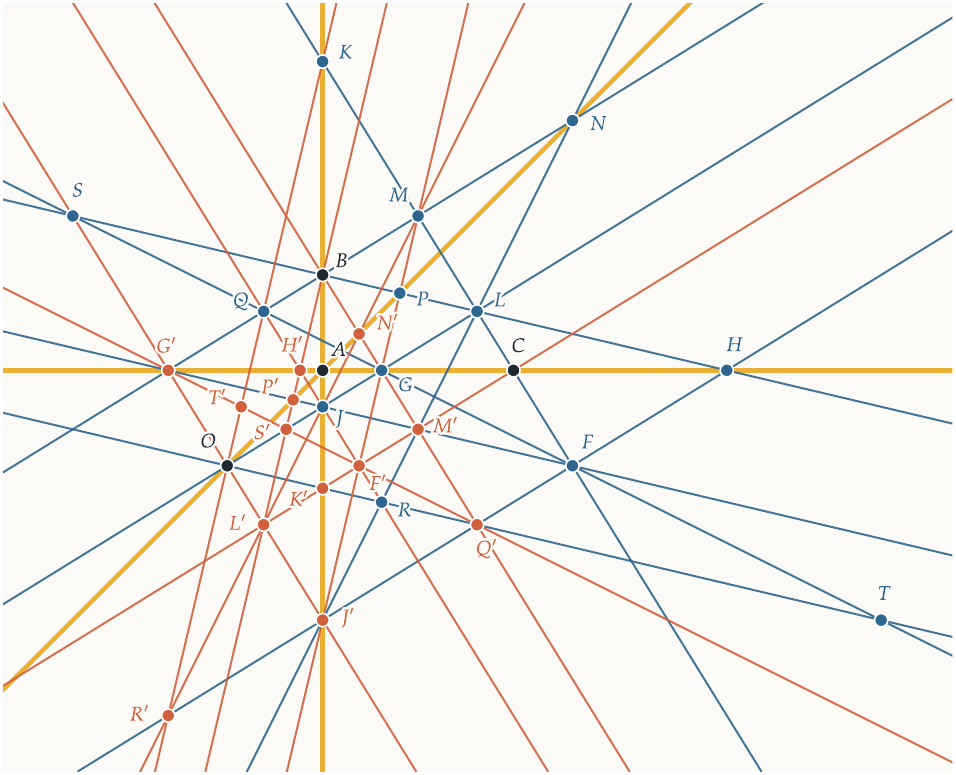}
\caption{The $30$ finite points of Theorem~\ref{small} and $21$ of the $22$ lines: three \textcolor{goldT}{self-conjugate lines}, the nine lines of the \textcolor{blueA}{table}, and their nine \textcolor{orangeA}{conjugates}. The last line is $\Linf$. Its six points are the common points of the parallel lines.}\label{fig36}
\end{figure}
In this section we prove Theorem~\ref{small}. Let $\ph=(1+\sqrt5)/2$, so $\ph^2=\ph+1$. A prime means that $\sqrt5$ is replaced by $-\sqrt5$, that is, $\ph$ by $1-\ph$. This respects sums and products, so if a point lies on a line, the primed point lies on the primed line. Consider the four points
\[ O(0,0),\quad A(1,1),\quad B(1,2),\quad C(3,1), \]
the thirteen points
\begin{gather*}
F(2+\ph,0),\; G(\ph,1),\; H(2+2\ph,1),\; J(1,\ph-1),\; K(1,1+2\ph),\; L(1+\ph,\ph),\\
M(2,1+\ph),\; N(2+\ph,2+\ph),\; P(1+\tfrac{\ph}2,1+\tfrac{\ph}2),\; Q(2-\ph,\ph),\\
R(\ph,\ph-2),\; S(-\ph,1+\ph),\; T(2+3\ph,-\ph),
\end{gather*}
their thirteen primed partners $F',\dots,T'$, and the six points at infinity in the directions
\[ U\,(1,2),\quad V\,(2,-1),\quad D\,(1,-\ph),\quad D'\,(1,\ph-1),\quad W\,(1,3-2\ph),\quad W'\,(1,1+2\ph). \]
These are $4+13+13+6=36$ different points. Figure~\ref{fig36} shows the 30 finite ones.

\Needspace{4\baselineskip}\smallskip\noindent\emph{Four self-conjugate lines.}
\begin{center}\small\renewcommand{\arraystretch}{1.18}\begin{tabular}{@{}l@{\quad}l@{\qquad\qquad}l@{\quad}l@{}}
$x=1$: & $A,B,J,J',K,K'$ & $y=x$: & $O,A,N,N',P,P'$\\
$y=1$: & $A,C,G,G',H,H'$ & $\Linf$: & $U,V,D,D',W,W'$
\end{tabular}\end{center}

\smallskip\noindent\emph{Nine further lines.} Substituting the coordinates and using $\ph^2=\ph+1$ confirms each entry.
\begin{center}\small
\renewcommand{\arraystretch}{1.18}\begin{tabular}{@{}r@{\enspace}l@{\quad}l@{\qquad}r@{\enspace}l@{\quad}l@{}}
\toprule
 & line & points & & line & points\\\midrule
1 & $x+(\ph-1)y=2+\ph$ & $D,C,F,K,L,M$ & 6 & $2x-y=2+\ph$ & $U,J',L,M',N,R$\\
2 & $x-\ph y=2+\ph$ & $D',F,H,J',Q',R'$ & 7 & $x+(1+2\ph)y=0$ & $W,O,K',Q',R,T$\\
3 & $x-\ph y=1-2\ph$ & $D',B,G',M,N,Q$ & 8 & $x+(1+2\ph)y=2+\ph$ & $W,F,G',J,M',P'$\\
4 & $x-\ph y=0$ & $D',O,G,J,L,S'$ & 9 & $x+(1+2\ph)y=3+4\ph$ & $W,B,H,L,P,S$\\
5 & $x+2y=2+\ph$ & $V,F,G,Q,S,T$ & & &\\
\bottomrule
\end{tabular}\end{center}

\smallskip\noindent\emph{Nine conjugate lines.} Priming these nine lines gives nine more, since every primed point is again in the set. It remains to see that all 22 lines are different. The nine lines have slopes $-\ph$, $\ph-1$ (three times), $-\frac12$, $2$ and $3-2\ph$ (three times). Priming exchanges $-\ph$ with $\ph-1$ and $3-2\ph$ with $1+2\ph$, and it fixes $-\frac12$ and $2$. Only lines of equal slope could coincide, and their right-hand sides differ: for slope $-\ph$, in the form $x+(\ph-1)y=c$, the values are $2+\ph$, $3-\ph$, $2\ph-1$, $0$, and priming gives the case of slope $\ph-1$; for slope $3-2\ph$, in the form $x+(1+2\ph)y=c$, they are $0$, $2+\ph$, $3+4\ph$, and priming gives the case of slope $1+2\ph$; for slopes $-\frac12$ and $2$ they are $2+\ph$ and $3-\ph$. None of these lines is vertical, horizontal, $y=x$ or $\Linf$. In total there are $4+9+9=22$ lines. As in Section~\ref{sec:stars}, a projective map makes all 36 points finite. \qed

\begin{remark}
A computer check shows that each of the 22 lines contains exactly six of the points and that no line contains more. The proof uses the field automorphism $\sqrt5\mapsto-\sqrt5$, which is not a symmetry of the real plane, in place of a geometric symmetry.
\end{remark}

\section{Proof of Theorem \ref{upper}}\label{sec:upper}
The proof combines the usual count of pairs with an inequality for line arrangements. Consider $L$ lines in the real projective plane, not all through one point, and let $t_m$ be the number of points that lie on exactly $m$ of them. The lines divide the plane into polygons. We call them \emph{faces}, and we let $s(f)\ge3$ be the number of sides of the face $f$. Euler's formula gives
\begin{equation}\label{eq:euler}
\sum_{m\ge2}(3-m)\,t_m=3+\sum_f\,(s(f)-3) .
\end{equation}
Melchior's inequality $t_2\ge3+\sum_{m\ge4}(m-3)t_m$ follows by omitting the last sum. The next inequality is stronger when $t_3$ is small.

\begin{theorem}\label{ineq}
If no point lies on more than $L-4$ of the $L$ lines, then
\[ 3t_2+4t_3\ge25+\sum_{m\ge4}(7m-25)\,t_m . \]
\end{theorem}
\begin{proof}
Call a vertex \emph{double} if it lies on exactly two lines. Give each corner of a face the weight $-\frac49$ if the vertex is double and $\frac29$ otherwise, and give each face the weight
\[ \omega(f)=\tfrac{25}9(s(f)-3)+\text{the sum of the weights of its corners}. \]
A vertex on $m$ lines is a corner of $2m$ faces. So the corners at a double vertex contribute $-\frac{16}9$, and the corners at a vertex on $m\ge3$ lines contribute $\frac{4m}9$. If we insert~\eqref{eq:euler}, we obtain
\[ \sum_f\omega(f)=t_2+\tfrac43t_3-\tfrac{25}3-\sum_{m\ge4}\tfrac{7m-25}3\,t_m . \]
We must therefore show that the total weight is not negative.

Call a side \emph{short} if both of its ends are double. A triangle has weight $\frac23$, $0$, $-\frac23$, $-\frac43$ if it has $0,1,2,3$ double corners, and it has $0,0,1,3$ short sides. Let each triangle of negative weight request $\frac23$ through each of its short sides. This is sufficient for it. Let $B$ denote a quadrilateral with four double corners. Its weight is $1$. A request that arrives at a face of type $B$ is passed on through the opposite side, which is again short.

\emph{Strips.} Suppose that a request leaves a triangle through a side on the line $c_0$. Let $a$ and $b$ be the two other lines through the ends of this side, and let $w$ be their intersection, which is the third corner of the triangle. Since the corners are double, all faces that the request traverses lie between $a$ and $b$. The request crosses lines $c_0,c_1,\dots$ that meet $a$ in consecutive vertices on the way back to $w$. So it traverses finitely many faces of type $B$, say $r\ge0$ of them, and then arrives at a face of another type. Suppose that this last face is a triangle. Its third corner is also $w$. Then the two triangles and the $r$ quadrilaterals fill one of the two regions into which $a$ and $b$ divide the plane. Every line that does not pass through $w$ crosses this region, so $c_0,\dots,c_r$ are all the lines that miss $w$. Hence $w$ lies on $L-r-1$ lines, and the hypothesis gives $r\ge3$.

\emph{Payments.} Each face of type $B$ reserves $\frac12$ for each of its two pairs of opposite sides. If a strip has triangles at both ends, its $r\ge3$ faces provide at least $\frac32\ge2\cdot\frac23$, which satisfies both requests. In every other case the last face $f$ of the strip is neither a triangle nor of type $B$, and it pays $\frac23$ through the short side at which the request arrives. It remains to show that such a face can pay $\frac23$ for each of its short sides.
\begin{itemize}[leftmargin=1.6em,itemsep=1pt,topsep=3pt]
\item If $s(f)=4$ and three corners are double, there are two short sides, and $\omega(f)=\frac53\ge\frac43$.
\item If $s(f)=4$ and exactly two adjacent corners are double, there is one short side, and $\omega(f)=\frac73$. In the remaining cases with $s(f)=4$ there is no short side, and $\omega(f)>0$.
\item If $s=s(f)\ge5$, then $\omega(f)-\frac23s\ge\frac{25}9(s-3)-\frac49s-\frac23s=\frac53(s-5)\ge0$.
\end{itemize}
So the total weight is not negative.
\end{proof}

Equality holds for example for the $15$ lines of symmetry of the icosahedron, where $(t_2,t_3,t_5)=(15,10,6)$. If all faces are triangles, then~\eqref{eq:euler} turns the theorem into $t_3\ge4+\sum_{m\ge5}(m-4)t_m$. This case is due to Geis~\cite[Corollary~1]{geis}.

\begin{proof}[Proof of Theorem \ref{upper}]
Let $n\ge4$, let $P$ be a set of $n^2$ points, and consider any $L\ge n+6$ of its rich lines. Let $m(x)$ be the number of these lines through the point $x$. Every line through $x$ contains at least $n-1$ further points of $P$ if $x\in P$, and at least $n$ if $x\notin P$. So $m(x)\le n+1\le L-5$, and Theorem~\ref{ineq} applies. We insert it into the count of pairs of lines and obtain
\[ \binom L2=\sum_{m\ge2}\binom m2t_m\ge\frac{25}3+\sum_{m\ge3}\eta(m)\,t_m,\qquad \eta(m)=\binom m2+\frac{7m-25}3 . \]
Here $\eta(m)>0$ for $m\ge3$, and
\[ \eta(m)-\frac{19m-55}3=\frac{(m-4)(m-5)}2\ge0 . \]
Since $19m-55<0$ for $m\le2$, we may sum over the points of $P$ only. Every line contains at least $n$ points of $P$, so
\[ \binom L2\ge\frac{25}3+\sum_{x\in P}\frac{19\,m(x)-55}3\ge\frac{25+19nL-55n^2}3 . \]
This is the inequality
\begin{equation}\label{eq:quad}
3L^2-(38n+3)L+110n^2-50\ge0 .
\end{equation}
Let $\varrho_-<\varrho_+$ be the roots of the left side. They are $\frac16\bigl(38n+3\mp\sqrt{124n^2+228n+609}\bigr)$, and they differ by more than $2$. Suppose that $P$ has more than $\varrho_-$ rich lines. Choose exactly $L=\lfloor\varrho_-\rfloor+1$ of them. Then $\varrho_-<L<\varrho_+$, which contradicts~\eqref{eq:quad} if $L\ge n+6$. For $n=4$ we have $L=16$, and in general $124n^2+228n+609\le(\sqrt{124}\,n+25)^2$ gives $\varrho_->4.47\,n-4\ge n+5$ for $n\ge4$. So $\Tn\le\varrho_-$. The square root is larger than $11.13\,n+10$, and this gives $\varrho_-<4.48\,n$.
\end{proof}

\section{Proof of Theorem \ref{barrier}}\label{sec:barrier}
We use two known results. The first is a case of a theorem of Raz, Sharir and de Zeeuw~\cite[Theorem~6.1]{rsz}.

\begin{theorem}[Raz, Sharir, de Zeeuw]\label{rszthm}
Let $C_1,C_2,C_3$ be irreducible algebraic curves in $\mathbb C^2$ of degree at most $d$, such that no line occurs twice among them and $C_1\cup C_2\cup C_3$ is neither a line nor a cubic curve. Let $S_i\subset C_i$ be sets of at most $M$ points. Then at most $B_d\,M^{11/6}$ triples in $S_1\times S_2\times S_3$ consist of three different collinear points, where $B_d$ depends only on $d$.
\end{theorem}

The condition that no line occurs twice is not stated in~\cite{rsz}, but it is needed: if $C_1=C_2$ is a line and $S_3$ contains a point of it, there are trivial collinear triples on this line.

\begin{theorem}[Roche-Newton, Warren {\cite[Theorem~1]{rnw}}]\label{rnwthm}
Let four pencils with different centres be given, and suppose that the centres do not all lie on one line. Choose at most $M$ lines from each of them. Then at most $B\,M^{11/6}$ points lie on a chosen line of each pencil, where $B$ is an absolute constant.
\end{theorem}

\begin{proof}[Proof of Theorem \ref{barrier}]
Let $R$ be the set of points of the dual plane that correspond to the rich lines. Suppose first that $e=0$, and let $L=\abs R$. By the theorem of Szemer\'edi and Trotter, $L=O(n)$. We choose the line at infinity of the dual plane so that it misses $R$. A line among the curves $C_i$ that is not real contains at most one real point. We remove these at most $k$ points from $R$, which changes only the constant $A$, so we may assume that all lines among the $C_i$ are real. A point $p$ of the original plane corresponds to a line $p^*$ of the dual plane, and $r(p)=\abs{p^*\cap R}$ is the number of rich lines through $p$. Every rich line contains at least $n$ points of $P$, hence
\begin{equation}\label{eq:inc}
nL\le\sum_{p\in P}r(p) .
\end{equation}

Assign to each point of $R$ one of the $k$ given curves that contains it. We call $p$ \emph{special} if $p^*$ is one of the curves. There are at most $k$ special points, and for them $r(p)\le L$. If $p$ is not special, then $r(p)\le kd$ by B\'ezout's theorem.

\emph{Claim.} If $p$ is not special and $r(p)\ge4$, then at least one of the following holds.
\begin{enumerate}[label=(\roman*),leftmargin=2.4em,itemsep=1pt,topsep=3pt]
\item The line $p^*$ contains three different points of $R$ whose assigned curves have a union of degree at least $4$, and no line occurs twice among these curves.
\item The line $p^*$ contains four points of $R$ whose assigned curves are four different lines.
\end{enumerate}

To prove the claim, take four points of $p^*\cap R$. No line is assigned to two of them, since this line would be $p^*$. If one of the assigned curves has degree at least $4$, we take its point and any two others. If one of them is a cubic $C$, then $p^*$ meets $C$ in at most three points. So another curve $C'\ne C$ is assigned to one of the four points, and we take both points and any third one. If one of them is a conic $C$, then at least two of the four points are not assigned to $C$. We take them and a point assigned to $C$. The curves assigned to these two points are different, or they are the same curve of degree at least $2$. In both cases the union has degree at least $4$. So (i) holds if one of the four assigned curves is not a line. If all of them are lines, they are different, and (ii) holds.

A triple as in (i) determines $p^*$ and hence $p$. We apply Theorem~\ref{rszthm} to each of the at most $k^3$ choices of three curves, and find that (i) holds for at most $k^3B_dL^{11/6}$ points $p$. In case (ii) the four lines are $q_1^*,\dots,q_4^*$ for four points $q_i$ of the original plane, and $p$ lies on a rich line of each of the pencils with centres $q_1,\dots,q_4$. By hypothesis the lines $q_i^*$ have no common point, so the points $q_i$ do not all lie on one line. Theorem~\ref{rnwthm}, applied to each of the at most $k^4$ choices of four pencils, shows that (ii) holds for at most $k^4B\,L^{11/6}$ points $p$. Now~\eqref{eq:inc} gives
\[ nL\le3n^2+kL+kd\,(k^3B_d+k^4B)\,L^{11/6}=3n^2+O_{k,d}(n^{11/6}), \]
and we divide by $n$. If $e>0$, we apply the same argument to the set $R$ of the rich lines that are not exceptional. The proof uses only that each line of $R$ contains at least $n$ points of $P$, so it gives $\abs R\le3n+A\,n^{5/6}$.
\end{proof}

\begin{remark}
Theorem~\ref{barrier} assumes that the rich lines lie on algebraic curves of the dual plane, but it allows pencils. A recent preprint of Sarkar~\cite{sarkar} would give a statement without an algebraic hypothesis: for fixed $K$, a set of $M$ points with at most $K$ on a line has $o(M^2)$ lines with four or more points. For $K=4$ this is a question of Erd\H{o}s~\cite[Problem 101]{bloom}. By duality and~\eqref{eq:inc}, if no point of the projective plane lies on more than $K$ rich lines, then there would be at most $3n+o(n)$ of them. So a constant larger than $3$ would need points on an unbounded number of rich lines. Each of our constructions in Theorems~\ref{main}--\ref{even2} contains such a point; for concentric stars it is the centre $O$.
\end{remark}

\section{Small cases}\label{sec:small}
Table~\ref{tab} lists the best values we know for small $n$. For $n=10$ and $n=16$ they come from Theorem~\ref{main}. The other sets were found by computer. We fixed a set of candidate lines with a large symmetry group and searched for few points that fill many of them, by integer programming and simulated annealing. The search itself proves nothing, but the sets are easy to verify. Every set is stored with exact coordinates in a cyclotomic field. A program reduces the coordinates modulo a large prime $p$ and lists all lines modulo $p$ with at least $n$ points. Points that are collinear are also collinear modulo $p$, and the program checks that the points stay different modulo $p$, so no rich line is missed. For each line of the list it then confirms by exact arithmetic in the cyclotomic field that its points are collinear, and that all points are real. This proves Proposition~\ref{comp} and the entries of Table~\ref{tab} that do not come from our theorems. Some of the sets have fewer than $n^2$ points, and we add generic points. The theorems of the introduction do not depend on a computer. For $n=11$ and $n=17$ the table improves on Theorem~\ref{odd}(b), and for $n=15$ on Theorem~\ref{mod3}, so the bounds of these theorems are not optimal for all $n$.

\begin{table}[tbp]\centering\small
\renewcommand{\arraystretch}{1.25}\setlength{\tabcolsep}{3.7pt}
\begin{tabular}{@{\hspace{3pt}}l*{13}{r}@{\hspace{3pt}}}
\toprule
$n$ & 6 & 7 & 8 & 9 & 10 & 11 & 12 & 13 & 14 & 15 & 16 & 17 & 18\\
$n^2$ & 36 & 49 & 64 & 81 & 100 & 121 & 144 & 169 & 196 & 225 & 256 & 289 & 324\\\midrule
from \cite{elkies} & 21 & 22 & 27 & 28 & 33 & 34 & 39 & 40 & 45 & 46 & 51 & 52 & 57\\
\textbf{best known to us} & \textbf{22} & \textbf{26} & \textbf{28} & \textbf{32} & \textbf{36} & \textbf{39} & \textbf{42} & \textbf{44} & \textbf{49} & \textbf{50} & \textbf{54} & \textbf{58} & \textbf{60}\\
upper bound & 25 & 29 & 34 & 38 & 43 & 47 & 52 & 56 & 61 & 65 & 70 & 74 & 79\\
\bottomrule
\end{tabular}
\caption{Sets of at most $n^2$ points in which the longest line has $n$ points: the number of lines of $n$. The second row is the bound of Elkies, $3n+3$ for even $n$ and $3n+1$ for odd $n$. If longer lines are allowed, \eqref{eq:elkies} gives $37$ for $n=11$. For $n=7$ the value $26$ follows from~\cite{roulleau}, see the text. The last row is Theorem~\ref{upper}. For $n=8$ and $n=12$, $63$ and $142$ points suffice.}\label{tab}
\end{table}

The value for $n=7$ is not new. Roulleau~\cite[Example~21 of the arXiv version]{roulleau} describes an arrangement of $50$ lines with $29$ points of multiplicity seven, which extends the configuration $(21_4)$ of Gr\"unbaum and Rigby~\cite{gr}. Its dual has $50$ points and $29$ lines of seven, and removing a point that lies on three of these lines leaves $49$ points and $26$ lines. The sets for $n=6$ and $n=8$ first appeared in~\cite{zenodo}. Friedman's collection of tree-planting problems~\cite{friedman} also lists $35$ points with $21$ lines of six and $37$ points with $23$ lines of six, both credited to T.~Francony. As far as we can tell from the pictures, neither gives more than $21$ lines for $36$ points when one point is added or deleted.

\begin{table}[tbp]\centering\small
\renewcommand{\arraystretch}{1.25}
\begin{tabular}{@{\hspace{3pt}}l*{6}{r}@{\hspace{3pt}}}
\toprule
$n$ & 20 & 24 & 25 & 26 & 30 & 31\\
points & 398 & 571 & 625 & 676 & 899 & 955\\
lines of $n$ & 65 & 76 & 81 & 85 & 96 & 97\\
excess over $3n$ & 5 & 4 & 6 & 7 & 6 & 4\\
\bottomrule
\end{tabular}
\caption{Larger sets with more lines than our theorems provide. No line contains more than $n$ points.}\label{tab2}
\end{table}

Table~\ref{tab2} lists some larger sets that have more lines than Theorems~\ref{main}--\ref{even2} provide. For $n=25$ and $n=26$ they come from two stars of $N=30$ lines whose radii have the ratio $(1+\sqrt5)/2$, as in the proof of Theorem~\ref{odd}(c). For $n=26$ the lines are $26$ of the $30$ axes, $58$ of the $60$ star lines and the line at infinity, and for $n=25$ they are $25$ axes and $56$ star lines. We did not find similar sets for $N=90$. The sets for $n=12$, $18$, $24$ and $30$ have a common structure. They use all $n$ axes and all $2n$ lines of two stars of $n$ lines with common axes, a few lines of a third star, namely $5$, $6$, $3$ and $5$, and, except for $n=18$, the line at infinity.

\section{Open problems}
\begin{problem}
Is there a constant $c>3$ such that $\Tn\ge cn$ for infinitely many $n$? Erd\H{o}s~\cite{erdos87} thought that perhaps there is not. By Theorem~\ref{upper} such a constant is less than $4.48$, and by Theorem~\ref{barrier} the rich lines cannot come from boundedly many pencils and curves of bounded degree if no four of the pencils have collinear centres. In Table~\ref{tab} the excess over $3n$ is $4,5,4,5,6,6,6,5,7,5,6,7,6$.
\end{problem}
\begin{problem}
Is $\Tn-3n$ unbounded?
\end{problem}
\begin{problem}
Is $\Tn>3n+3$ for every even $n\ge6$? By Corollary~\ref{answer} the smallest open case is $n=32$, and the classes $n\equiv0$ and $n\equiv2\pmod6$ are open apart from $n\equiv30$ and $n\equiv26\pmod{60}$ and finitely many $n$.
\end{problem}

\medskip\noindent{\small\textbf{Data.} The exact coordinates of all sets in Section~\ref{sec:small} are available at \url{https://github.com/nishant7309/rich-lines}.}

\medskip\noindent{\small\textbf{Formal proofs.} Theorems~\ref{main}--\ref{small}, the bound of Lemma~\ref{poly}, and Proposition~\ref{comp} except for the value at $n=30$ have been proved in the proof assistant Lean~4 with the library Mathlib. In particular, every negative answer in Corollary~\ref{answer} has a formal proof. In some places the formal proofs differ in detail from the proofs given here. Theorems~\ref{upper} and~\ref{barrier} have not been formalized. The files are in the same repository.}

\medskip\noindent{\small\textbf{Use of AI tools.} Claude, a large language model made by Anthropic, was used extensively in this work: to search for the point sets, to find and check the proofs, to write the formal proofs, and to draft the text. The author takes full responsibility for the contents.}

\end{document}